\documentclass[11pt]{amsart}
\usepackage[margin=1in]{geometry}
\usepackage{amsmath,amssymb,amsthm,mathrsfs}
\usepackage{booktabs,tabularx,array}
\usepackage{enumitem}
\usepackage[hidelinks,unicode]{hyperref}
\DeclareMathOperator{\gd}{gd}
\DeclareMathOperator{\sech}{sech}

\DeclareMathOperator{\Gal}{Gal}
\DeclareMathOperator{\Tr}{Tr}

\DeclareMathOperator{\sgn}{sgn}

\newcommand{\Q}{\mathbb{Q}}
\newcommand{\Z}{\mathbb{Z}}
\newcommand{\R}{\mathbb{R}}
\newcommand{\C}{\mathbb{C}}
\newcommand{\e}{\mathrm{e}}

\newtheorem{theorem}{Theorem}[section]
\newtheorem{lemma}[theorem]{Lemma}
\newtheorem{proposition}[theorem]{Proposition}

\theoremstyle{definition}
\newtheorem{definition}[theorem]{Definition}
\newtheorem{example}[theorem]{Example}
\theoremstyle{remark}
\newtheorem{remark}[theorem]{Remark}
\numberwithin{equation}{section}

\begin{document}

\title[Odd zeta values and the secant kernel, I]
{Odd zeta values and the secant kernel, I:\\ Cyclotomic approximants from the discrete cosine transform}

\author{Jesse D.\ Wei}
\address{Department of Computer Science, University of North Carolina, Chapel Hill,
NC 27599, USA}
\email{jesse@cs.unc.edu}

\author{Guo Wei}
\address{Department of Mathematics and Computer Science, University of North Carolina at
Pembroke, Pembroke, NC 28372, USA}
\email{guo.wei@uncp.edu}

\subjclass[2020]{Primary 11M06; Secondary 11R18, 11J72, 65T50, 11G50}
\keywords{Odd zeta values; Dirichlet beta function; discrete cosine transform;
cyclotomic fields; Weil height; periodic Dirichlet series; integral representation}

\begin{abstract}
For every $n\ge1$, the cosine series
$\sum_{\ell\ge1}(-1)^{\ell-1}(2\ell-1)^{-(2n+1)}\cos((2\ell-1)t)$ sums on $|t|\le\frac{\pi}{2}$ to
the polynomial $P_{2n}(t)=\sum_{r=0}^{n}(-1)^r\beta(2n+1-2r)\frac{t^{2r}}{(2r)!}$, where $\beta$
is the Dirichlet beta function. We apply the orthogonal discrete cosine transform of type IV
(\mbox{DCT-IV}) to this series to replace its alternating signs $(-1)^{\ell-1}$ by signs that are
constant on long blocks. Sampling the series at the \mbox{DCT-IV} nodes
$\theta_k=\frac{(2k-1)\pi}{4m}$ with weights $c_k=\frac1m\sec\theta_k$ gives the sums
$S_{n,m}=\sum_{k=1}^{m}c_kP_{2n}(\theta_k)=\pi^{2n+1}A_{n,m}$, with $A_{n,m}$ in the real
cyclotomic field $\Q(\omega_{8m})^+$, where $\omega_{8m}=\e^{2\pi i/(8m)}$. By an aliasing
identity, $S_{n,m}$ is the value at $s=2n+1$ of a Dirichlet series with periodic coefficients,
supported on the odd positive integers, whose signs are constant on blocks of $2m$ consecutive
odd integers and alternate from block to block. Moreover,
$0<(1-2^{-2n-1})\zeta(2n+1)-S_{n,m}\le(4m-1)^{-2n}/(2n)$.
Since $S_{n,m}$ is a midpoint
Riemann sum for $\frac{2}{\pi}\int_0^{\pi/2}P_{2n}(t)\sec t\,dt$, letting $m\to\infty$ gives
$\zeta(2n+1)=\frac{1}{1-2^{-2n-1}}\cdot\frac{2}{\pi}\int_0^{\pi/2}P_{2n}(t)\sec t\,dt$.
For an odd prime $p$ we determine the degrees and Weil heights of the weights $c_k$ from their
stabilizers in $\Gal(\Q(\omega_{8p})^+/\Q)$. Using a character-sum argument based on
$L(1,\chi)\ne0$, we prove that the weights span a $\Q$-vector space of dimension exactly
$p-1$, with a single explicit linear relation. We deduce that $A_{n,p}$ generates
$\Q(\omega_{8p})^+$, so that $\deg A_{n,p}=2(p-1)$, and that
$h(A_{n,p})\le(2n+1)\log p+O_n(\log\log p)$. Finally, we explain why the degree and height of
these approximants alone cannot decide the arithmetic nature of their limit
$(1-2^{-2n-1})\zeta(2n+1)/\pi^{2n+1}$.

\end{abstract}

\maketitle
\tableofcontents

\section{Introduction}\label{sec:intro}

\subsection{Background}
Euler evaluated the Riemann zeta function at the even positive integers,
\[
  \zeta(2n)=(-1)^{n+1}\frac{B_{2n}(2\pi)^{2n}}{2\,(2n)!},\qquad n\ge1,
\]
so that every $\zeta(2n)$ is a rational multiple of $\pi^{2n}$ and is transcendental by
Lindemann's theorem. No comparable formula is known for the values at odd integers
$\zeta(3),\zeta(5),\zeta(7),\dots$, and their arithmetic nature remains largely unknown.
Ap\'ery proved in 1978 that $\zeta(3)$ is irrational \cite{Apery,vdPoorten,Beukers79}. Rivoal and
Ball--Rivoal proved that infinitely many of the values $\zeta(2n+1)$ are irrational
\cite{Rivoal,BallRivoal}, and Zudilin proved that at least one of $\zeta(5)$, $\zeta(7)$,
$\zeta(9)$, $\zeta(11)$ is irrational \cite{Zudilin}. Lower bounds for the number of irrational
values among $\zeta(3),\zeta(5),\dots,\zeta(s)$ were obtained by Fischler, Sprang and Zudilin
\cite{FSZ} and improved by Lai and Yu \cite{LaiYu} and Lai \cite{Lai26}, and Fischler showed
that at least $0.21\sqrt{s/\log s}$ of $1,\zeta(3),\dots,\zeta(s)$ are linearly independent over $\Q$
\cite{Fischler26}. Brown gave a geometric framework for such irrationality proofs through
periods of moduli spaces of curves of genus zero \cite{Brown16}, and Calegari, Dimitrov and
Tang proved the linear independence of $1$, $\zeta(2)$ and $L(2,\chi_{-3})$ \cite{CDT}. Most
recently, Fauzan posted a proof that $\zeta(5)$ is irrational, based on Hankel determinants
\cite{Fauzan}; the argument has been formalized in proof assistants \cite{AFPzeta5}, and the
method has already been extended to show the linear independence of $1$, $\zeta(3)$ and
$\zeta(4)$ \cite{Lai134} and to improve the counts above \cite{FLSZ}. The period conjecture of
Kontsevich and Zagier \cite{KZ} and its motivic refinements \cite{Andre,Brown,HuberMS} predict
that $\pi,\zeta(3),\zeta(5),\dots$ are algebraically independent. In December 2026 OpenAI posted
an unrefereed preprint claiming a proof of this algebraic independence \cite{OAIzeta}; the Lean
statement of its main theorem has been compiled and checked independently \cite{SutherlandZeta}.
The results of the present paper do not depend on it.

There is a large literature on series and integral representations of odd zeta values:
Ramanujan's formula for $\zeta(2n+1)$ and its extensions by Grosswald and others
\cite{BerndtII,Grosswald70,Grosswald72,BerndtStraub}, rapidly convergent series
\cite{CvijovicKlinowski,Srivastava99,Katsurada,BBC}, and the collections
\cite{SrivastavaChoi,GR}. The
present paper approaches $\zeta(2n+1)$ through a specific discretization, the discrete
cosine transform of type~IV (DCT-IV), and studies the arithmetic structure that this
discretization reveals. This is the first of two papers. Part~II \cite{WeiII} studies the
integral representation obtained here through the Euler--secant moment constants, proves
that the relevant antiderivatives are not elementary, and develops the arithmetic of the
associated mean value points (Gudermann pairs).

\subsection{The construction}
For $n\ge0$ let
\[
  P_{2n}(t)=\sum_{r=0}^{n}(-1)^r\beta(2n+1-2r)\frac{t^{2r}}{(2r)!},
  \qquad
  \beta(s)=\sum_{\ell\ge1}\frac{(-1)^{\ell-1}}{(2\ell-1)^s},
\]
so $P_0=\beta(1)=\frac{\pi}{4}$, $P_2(t)=\beta(3)-\beta(1)\frac{t^2}{2}$, and so on. For
$|t|\le\frac{\pi}{2}$, $P_{2n}$ is the sum of the cosine series
$\sum_{\ell\ge1}(-1)^{\ell-1}\cos((2\ell-1)t)/(2\ell-1)^{2n+1}$
(Lemma~\ref{lem:P-fourier}). Sampling this series at the nodes
$\theta_k=\frac{(2k-1)\pi}{4m}$, $1\le k\le m$, and weighting by the solution
\[
  c_k=\frac1m\sec\theta_k
\]
of the DCT-IV system
$\sum_k\cos((2\ell-1)\theta_k)\,c_k=(-1)^{\ell-1}$ $(1\le\ell\le m)$, we obtain the sums
\[
  S_{n,m}=\sum_{k=1}^{m}P_{2n}(\theta_k)\,c_k .
\]
On the one hand, $S_{n,m}$ is the midpoint Riemann sum for
$\frac{2}{\pi}\int_0^{\pi/2}P_{2n}(t)\sec t\,dt$. On the other hand, the orthogonality of the
DCT-IV basis, together with an aliasing identity, shows that $S_{n,m}$ is a periodic
Dirichlet series that differs from $\lambda(2n+1)=(1-2^{-2n-1})\zeta(2n+1)$ by at most
$(4m-1)^{-2n}/(2n)$. Comparing the two limits gives our first main result.

\begin{theorem}[Theorems~\ref{thm:dct-limit} and~\ref{thm:intrep}]\label{thm:A}
For every $n\ge1$,
\[
  \zeta(2n+1)=\frac{1}{1-2^{-(2n+1)}}\cdot\frac{2}{\pi}\int_0^{\pi/2}P_{2n}(t)\sec t\,dt .
\]
Moreover, $S_{n,m}=\pi^{2n+1}A_{n,m}$ with $A_{n,m}\in\Q(\omega_{8m})^+$, where
$\omega_{8m}=\e^{2\pi i/(8m)}$ and $^+$ denotes the maximal real subfield, and
\[
  0<(1-2^{-(2n+1)})\zeta(2n+1)-S_{n,m}\le\frac{(4m-1)^{-2n}}{2n}.
\]
\end{theorem}

For $n=1$ the representation reads
$\zeta(3)=\frac{1}{14}\int_0^{\pi/2}(\pi^2-4t^2)\sec t\,dt$. This particular identity can be
deduced from classical evaluations of $\int_0^{\pi/2}x^k/\sin x\,dx$
(Remark~\ref{rem:classical}), and we make no claim of priority for the integral
representation itself. The contributions of this paper lie rather in the DCT
approximants with their explicit error bound and cyclotomic structure, in the
block-sign series they produce, and in the arithmetic analysis of the approximants that
follows.

\subsection{Arithmetic of the approximants}
For $m=p$ an odd prime, the weights $c_k=\frac1p\sec\frac{(2k-1)\pi}{4p}$ have degree
$2(p-1)$, except for the middle weight $c_{(p+1)/2}=\frac{\sqrt2}{p}$, which has degree $2$.
The non-middle weights have absolute logarithmic height
$h(c_k)=\log p+\frac{1}{p-1}\log\frac{\csc(\pi/4p)}{p}$. Both facts follow from the action of
$\Gal(\Q(\omega_{8p})^+/\Q)$ and its stabilizers (Theorem~\ref{thm:ck}). The $\Q$-span of $c_1,\dots,c_p$ has dimension exactly $p-1$: the
non-middle weights are linearly independent, by a character-sum argument that reduces to
$L(1,\chi)\ne0$, and the middle weight satisfies the explicit relation
$\sum_{k\ne(p+1)/2}(-1)^{\lfloor k/2\rfloor}c_k=\bigl((-1)^{(p-1)/2}p-\chi_8(p)\bigr)c_{(p+1)/2}$
(Theorem~\ref{thm:span}). From this we prove that the automorphism $\sigma_{4p-1}$ sends
$A_{n,p}$ to $-A_{n,p}$, that $A_{n,p}$ generates the full field $\Q(\omega_{8p})^+$, so that
$\deg A_{n,p}=2(p-1)$ for all $n\ge1$ and all odd primes $p$ (Theorem~\ref{thm:deg-full}), and that
$h(A_{n,p})\le(2n+1)\log p+O_n(\log\log p)$. The proof of Theorem~\ref{thm:deg-full} is analytic
for $p\ge37$ and for $p=3$, and uses a short finite computation for $5\le p\le31$. We explain why degree and height growth
of approximants cannot by themselves decide the arithmetic nature of the limit.

The same method evaluates every series $\sum_{j\ \mathrm{odd}}g(j)j^{-(2n+1)}$ whose signs come in
blocks of $M$ consecutive odd integers (Theorem~\ref{thm:block}); for example
\[
  1+\frac1{3^3}+\frac1{5^3}-\frac1{7^3}-\frac1{9^3}-\frac1{11^3}+\cdots=\frac{29\pi^3}{864},
  \qquad
  \sum_{j\ \mathrm{odd}}\frac{g_5(j)}{j^3}=\frac{(1+60\sqrt5)\pi^3}{4000}.
\]
This recovers and explains the evaluations of such series by Balanzario's formula
\cite{Balanzario}. The value divided by $\pi^{2n+1}$ lies in a real cyclotomic field, and in
every case we computed it generates that field (Proposition~\ref{prop:block-degree}).

\subsection{Organization}
Section~\ref{sec:prelim} collects notation and facts about heights. Section~\ref{sec:dct}
contains the DCT construction, the error bound and the block-sign series, and
Section~\ref{sec:intrep} the integral representation, together with a probabilistic form of
$P_{2n}$ (Remark~\ref{rem:P-prob}) and the analytic family in $s$ of which $P_{2n}$ is the member
$s=2n+1$ (Remark~\ref{rem:P-family}); the latter explains why $\zeta(2n+1)$ enters only through the
secant integral and never through values of $P_{2n}$. Section~\ref{sec:Anm} treats the degrees,
heights and linear relations of the weights and of the approximants $A_{n,p}$.
Section~\ref{sec:concl} lists open problems, and Appendix~\ref{app:numerics} contains numerical
data.

\section{Preliminaries}\label{sec:prelim}

\subsection{Dirichlet series and Euler numbers}
For $\Re s>1$ we use
\[
  \lambda(s)=\sum_{\ell\ge1}\frac{1}{(2\ell-1)^s}=(1-2^{-s})\zeta(s),\qquad
  \beta(s)=\sum_{\ell\ge1}\frac{(-1)^{\ell-1}}{(2\ell-1)^s},
\]
and $\beta(1)=\frac{\pi}{4}$. The Euler numbers $E_{2m}$ are defined by
\[
  \sec t=\sum_{m\ge0}\frac{|E_{2m}|}{(2m)!}\,t^{2m},\qquad |t|<\frac{\pi}{2},
\]
with $|E_0|,|E_2|,|E_4|,|E_6|,\dots=1,1,5,61,\dots$; all coefficients are positive. The
values of $\beta$ at odd integers are rational multiples of odd powers of $\pi$:
\begin{equation}\label{eq:beta-odd}
  \beta(2m+1)=\frac{|E_{2m}|}{4^{m+1}(2m)!}\,\pi^{2m+1},\qquad m\ge0,
\end{equation}
so $\beta(1)=\frac{\pi}{4}$, $\beta(3)=\frac{\pi^3}{32}$, $\beta(5)=\frac{5\pi^5}{1536}$. In
particular $\beta(2m+1)/\pi^{2m+1}\in\Q$. Equivalently,
\begin{equation}\label{eq:euler-beta}
  \frac{|E_{2m}|}{(2m)!}\Bigl(\frac{\pi}{2}\Bigr)^{2m+1}=2\beta(2m+1).
\end{equation}
Since $1-3^{-s}\le\beta(s)\le1$ for real $s\ge1$, we have $0\le1-\beta(2m+1)\le3^{-2m-1}$.

\subsection{Heights}
For an algebraic number $\alpha$ of degree $d$ with minimal polynomial
$a_0\prod_{j=1}^{d}(X-\alpha_j)\in\Z[X]$, the absolute logarithmic Weil height is
\[
  h(\alpha)=\frac1d\Bigl(\log|a_0|+\sum_{j=1}^{d}\log\max(1,|\alpha_j|)\Bigr).
\]
We use the standard properties \cite{BombieriGubler}: $h(\alpha^{-1})=h(\alpha)$,
$h(\alpha^k)=|k|h(\alpha)$, $h(\alpha\beta)\le h(\alpha)+h(\beta)$,
$h(\alpha_1+\dots+\alpha_N)\le h(\alpha_1)+\dots+h(\alpha_N)+\log N$, and
$h(a/b)=\log\max(|a|,|b|)$ for coprime integers $a,b$. An algebraic integer all of whose
conjugates have absolute value at most $B\ge1$ has height at most $\log B$.

\section{The discrete cosine transform construction}\label{sec:dct}

\subsection{A cosine series for $P_{2n}$}

\begin{lemma}\label{lem:P-fourier}
For $n\ge1$ and $|t|\le\frac{\pi}{2}$, and for $n=0$ and $|t|<\frac{\pi}{2}$,
\[
  P_{2n}(t)=\sum_{\ell\ge1}(-1)^{\ell-1}\frac{\cos\bigl((2\ell-1)t\bigr)}{(2\ell-1)^{2n+1}} .
\]
In particular $P_{2n}\bigl(\frac{\pi}{2}\bigr)=0$ for $n\ge1$.
\end{lemma}

\begin{proof}
Denote the right-hand side by $G_n(t)$. For $n=0$, $G_0(t)=\frac{\pi}{4}$ on
$(-\frac{\pi}{2},\frac{\pi}{2})$; this is the classical Fourier series of the square wave
$\frac{\pi}{4}\sgn(\cos t)$. For $n\ge1$ the series for $G_n$ converges absolutely and
uniformly on $\R$, and termwise differentiation twice is justified for $n\ge2$ and gives
$G_n''=-G_{n-1}$; for $n=1$, $G_1'(t)=-\sum_\ell(-1)^{\ell-1}\sin((2\ell-1)t)/(2\ell-1)^2$
converges uniformly, and integrating the identity $G_0=\frac{\pi}{4}$ shows
$G_1'(t)=-\frac{\pi}{4}t$ on $(-\frac{\pi}{2},\frac{\pi}{2})$, so again $G_1''=-G_0$ there.
On the other hand,
\[
  P_{2n}''(t)=\sum_{r=1}^{n}(-1)^r\beta(2n+1-2r)\frac{t^{2r-2}}{(2r-2)!}=-P_{2n-2}(t).
\]
Both $G_n$ and $P_{2n}$ are even, so $G_n'(0)=P_{2n}'(0)=0$, and $G_n(0)=\beta(2n+1)=P_{2n}(0)$.
By induction on $n$, $G_n$ and $P_{2n}$ satisfy the same second-order linear differential
equation with the same initial values at $0$, hence coincide on
$(-\frac{\pi}{2},\frac{\pi}{2})$, and by continuity on $[-\frac{\pi}{2},\frac{\pi}{2}]$ when
$n\ge1$. Finally $\cos((2\ell-1)\frac{\pi}{2})=0$ gives $P_{2n}(\frac{\pi}{2})=0$.
\end{proof}

\begin{remark}[A second proof: term-by-term expansion]\label{rem:second-proof}
Lemma~\ref{lem:P-fourier} can also be obtained by expanding each power $t^{2r}$ separately
in the odd cosines and adding. For $r\ge0$ and $0\le t<\frac{\pi}{2}$, integration by parts
gives
\[
  t^{2r}=\frac{4}{\pi}\sum_{\ell\ge1}(-1)^{\ell-1}\cos((2\ell-1)t)
  \sum_{j=0}^{r}(-1)^j\frac{(2r)!}{(2r-2j)!}\,
  \frac{(\pi/2)^{2r-2j}}{(2\ell-1)^{2j+1}} ;
\]
for $r=0$ this is the square-wave series. The coefficients decay only like $\ell^{-1}$, since
$t^{2r}$ does not vanish at $\frac{\pi}{2}$. If we multiply by
$(-1)^r\beta(2n+1-2r)/(2r)!$ and sum over $0\le r\le n$, then, with $s=r-j$, the coefficient of
$(-1)^{\ell-1}\cos((2\ell-1)t)\,(2\ell-1)^{-2j-1}$ is
\[
  \frac{4}{\pi}\sum_{s=0}^{n-j}(-1)^s\beta\bigl(2(n-j)+1-2s\bigr)\frac{(\pi/2)^{2s}}{(2s)!}
  =\frac{4}{\pi}\,P_{2(n-j)}\Bigl(\frac{\pi}{2}\Bigr).
\]
Since $P_{2(n-j)}(\frac{\pi}{2})=0$ for $j<n$ and $P_0=\frac{\pi}{4}$, only $j=n$ survives,
with coefficient $1$, and the sum is the series of Lemma~\ref{lem:P-fourier}: the slowly
convergent parts of the individual expansions cancel. For example, for $n=2$, with
$P_4(t)=\beta(5)-\beta(3)\frac{t^2}{2!}+\beta(1)\frac{t^4}{4!}
=\frac{5\pi^5}{1536}-\frac{\pi^3}{64}t^2+\frac{\pi}{96}t^4$, the three terms contribute to the
coefficients of $(2\ell-1)^{-1}$, $(2\ell-1)^{-3}$, $(2\ell-1)^{-5}$, after the common
factor $\frac{4}{\pi}$ is removed, as follows:
\[
  {\renewcommand{\arraystretch}{2.1}
  \begin{array}{r|ccc}
   & (2\ell-1)^{-1} & (2\ell-1)^{-3} & (2\ell-1)^{-5}\\ \hline
  \beta(5) & \dfrac{5\pi^5}{1536} & & \\
  -\beta(3)\,t^2/2! & -\dfrac{6\pi^5}{1536} & \dfrac{\pi^3}{32} & \\
  \beta(1)\,t^4/4! & \dfrac{\pi^5}{1536} & -\dfrac{\pi^3}{32} & \dfrac{\pi}{4}\\ \hline
  \text{sum} & 0=P_4(\tfrac{\pi}{2}) & 0=P_2(\tfrac{\pi}{2}) & \dfrac{\pi}{4}=P_0
  \end{array}}
\]
The first column is $(5-6+1)\frac{\pi^5}{1536}=0$, the second is
$\frac{\pi^3}{32}-\frac{\pi^3}{32}=0$, and what remains is the series of
Lemma~\ref{lem:P-fourier} for $n=2$. This argument is independent of the
proof above provided $P_{2(n-j)}(\frac{\pi}{2})=0$ ($j<n$) is established separately, which the
generating function of Remark~\ref{rem:P-gen} does, using only the partial fraction
expansion of the secant.
\end{remark}

\begin{remark}[Truncated cosine form]\label{rem:trunc-cos}
Let $K_n(x)=\sum_{r=0}^{n}(-1)^r\frac{x^{2r}}{(2r)!}$ be the cosine series truncated at
degree $2n$. Comparing coefficients of $t^{2r}$ gives, for all real $t$,
\[
  P_{2n}(t)=\sum_{\ell\ge1}\frac{(-1)^{\ell-1}}{(2\ell-1)^{2n+1}}\,K_n\bigl((2\ell-1)t\bigr),
\]
where the series is summed coefficientwise; the coefficient of $t^{2n}$ involves the series for
$\beta(1)=\frac{\pi}{4}$, which converges only conditionally. Lemma~\ref{lem:P-fourier} says that on
$|t|\le\frac{\pi}{2}$ the truncation may be removed: replacing $K_n$ by $\cos$ does not
change the sum. Formally, this reflects the vanishing of $\beta(2n+1-2r)$ for $r>n$, since
$\beta$ vanishes at the negative odd integers.
\end{remark}

\begin{remark}[Origin of the construction]\label{rem:tent}
The construction was found by starting from the tent function $f$ on $[0,3]$ with peak
at $x=\frac32$, extended to an odd $6$-periodic function, whose antiderivative $F$ has
the cosine series
\[
  F(x)=\frac{36}{\pi^3}\sum_{\ell\ge1}\frac{(-1)^{\ell-1}}{(2\ell-1)^3}
       \Bigl(1-\cos\frac{(2\ell-1)\pi x}{3}\Bigr),
  \qquad F(x)=\frac{x^2}{2}\ \ (0\le x\le\tfrac32).
\]
Integrating $F$ repeatedly and comparing the polynomial and Fourier expressions on
$[0,\frac32]$ yields Lemma~\ref{lem:P-fourier} under the substitution $t=\frac{\pi x}{3}$.
Evaluating at special points also gives periodic Dirichlet series identities, for
example $\sum_{\ell\ge1}\chi(\ell)(2\ell-1)^{-3}=\frac{3\sqrt2}{4}\beta(3)$ for the period-$4$
sign pattern $\chi=(1,1,-1,-1)$. These identities are the cases $M=1,2,3$ of
Theorem~\ref{thm:block} below.
\end{remark}

\subsection{The DCT-IV system}
Fix $m\ge1$ and put
\[
  \theta_k=\frac{(2k-1)\pi}{4m},\qquad 1\le k\le m .
\]
These are the midpoints of the $m$ equal subintervals of $[0,\frac{\pi}{2}]$. The matrix
$B=\bigl(\cos((2\ell-1)\theta_k)\bigr)_{1\le\ell,k\le m}$ is the (unnormalized) DCT-IV
matrix \cite{Strang,BritanakYipRao}.

\begin{lemma}\label{lem:dct-orth}
For $1\le\ell,\ell'\le m$,
\[
  \sum_{k=1}^{m}\cos\bigl((2\ell-1)\theta_k\bigr)\cos\bigl((2\ell'-1)\theta_k\bigr)
  =\frac{m}{2}\,\delta_{\ell\ell'} .
\]
Consequently $B^{-1}=\frac{2}{m}B^{T}$.
\end{lemma}

\begin{proof}
For $\varphi\notin\pi\Z$ one has $\sum_{k=1}^{m}\cos((2k-1)\varphi)=\frac{\sin(2m\varphi)}{2\sin\varphi}$.
Put $a=(2\ell-1)\theta_k$ and $b=(2\ell'-1)\theta_k$. Then
$\cos a\cos b=\frac12\bigl(\cos(a-b)+\cos(a+b)\bigr)$ with
$a-b=(\ell-\ell')\frac{(2k-1)\pi}{2m}$ and $a+b=(\ell+\ell'-1)\frac{(2k-1)\pi}{2m}$. For an
integer $j$ with $0<|j|<2m$, taking $\varphi=\frac{j\pi}{2m}$ gives
$\sum_{k}\cos\bigl(j\frac{(2k-1)\pi}{2m}\bigr)=\frac{\sin(j\pi)}{2\sin(j\pi/2m)}=0$. Since
$1\le\ell+\ell'-1\le2m-1$ and $|\ell-\ell'|\le m-1$, the sum over $k$ of
$\cos(a+b)$ is always $0$, and so is the sum over $k$ of $\cos(a-b)$ unless $\ell=\ell'$. When
$\ell=\ell'$, we have $a-b=0$ for every $k$, so the left-hand side equals $\frac12\cdot m=\frac{m}{2}$.
\end{proof}

\begin{lemma}\label{lem:ck}
The unique solution of
\[
  \sum_{k=1}^{m}\cos\bigl((2\ell-1)\theta_k\bigr)\,c_k=(-1)^{\ell-1},\qquad 1\le\ell\le m,
\]
is $c_k=\frac1m\sec\theta_k$.
\end{lemma}

\begin{proof}
By Lemma~\ref{lem:dct-orth}, $c_k=\frac2m\sum_{\ell=1}^{m}(-1)^{\ell-1}\cos((2\ell-1)\theta_k)$.
With $q=-e^{2i\theta_k}$,
\[
  \sum_{\ell=1}^{m}(-1)^{\ell-1}e^{i(2\ell-1)\theta_k}
  =e^{i\theta_k}\frac{1-q^m}{1-q}
  =\frac{1-(-1)^me^{2im\theta_k}}{2\cos\theta_k},
\]
because $1-q=1+e^{2i\theta_k}=2e^{i\theta_k}\cos\theta_k$. Since
$2m\theta_k=(2k-1)\frac{\pi}{2}$, the number $e^{2im\theta_k}=\pm i$ is purely imaginary,
so the real part of the right-hand side is $\frac{1}{2\cos\theta_k}$. Hence $c_k=\frac{2}{m}\cdot\frac{1}{2\cos\theta_k}$.
\end{proof}

The key additional fact is that the same weights reproduce the values $\pm1$ at
\emph{all} odd frequencies, not only at the first $m$.

\begin{lemma}[Aliasing]\label{lem:alias}
For $\ell\ge1$ put $T_\ell=\sum_{k=1}^{m}\cos((2\ell-1)\theta_k)\,c_k$ and
$\varepsilon_\ell=(-1)^{\ell-1}T_\ell$. Then
\[
  \varepsilon_\ell=\begin{cases}+1,&(\ell-1)\bmod 4m\in\{0,1,\dots,2m-1\},\\
                                 -1,&(\ell-1)\bmod 4m\in\{2m,\dots,4m-1\}.\end{cases}
\]
\end{lemma}

\begin{proof}
For $1\le\ell\le m$, $\varepsilon_\ell=1$ by Lemma~\ref{lem:ck}. Replacing $2\ell-1$ by
$(2\ell-1)+8m$ changes $(2\ell-1)\theta_k$ by $2(2k-1)\pi$, so $T_{\ell+4m}=T_\ell$. If
$\ell'=2m+1-\ell$, then $2\ell'-1=4m-(2\ell-1)$ and
$\cos((2\ell'-1)\theta_k)=\cos((2k-1)\pi-(2\ell-1)\theta_k)=-\cos((2\ell-1)\theta_k)$, so
$T_{\ell'}=-T_\ell$ and $\varepsilon_{\ell'}=(-1)^{2m-\ell}(-T_\ell)=\varepsilon_\ell$. If
$\ell''=4m+1-\ell$, then $2\ell''-1=8m-(2\ell-1)$, so $T_{\ell''}=T_\ell$ and
$\varepsilon_{\ell''}=(-1)^{4m-\ell}T_\ell=-\varepsilon_\ell$. These three rules determine
$\varepsilon_\ell$ for every $\ell$ and give the stated pattern.
\end{proof}

\subsection{The approximants}

\begin{definition}\label{def:Snm}
For $n\ge1$ and $m\ge1$ put
\[
  S_{n,m}=\sum_{k=1}^{m}P_{2n}(\theta_k)\,c_k=\frac1m\sum_{k=1}^{m}P_{2n}(\theta_k)\sec\theta_k ,
  \qquad A_{n,m}=\pi^{-(2n+1)}S_{n,m}.
\]
\end{definition}

\begin{theorem}\label{thm:dct-limit}
For $n,m\ge1$,
\[
  S_{n,m}=\sum_{\ell\ge1}\frac{\varepsilon_\ell}{(2\ell-1)^{2n+1}}
\]
with $\varepsilon_\ell$ as in Lemma~\ref{lem:alias}. Consequently
\[
  0<\lambda(2n+1)-S_{n,m}\le\frac{(4m-1)^{-2n}}{2n},
\]
and in particular $S_{n,m}\to\lambda(2n+1)=(1-2^{-2n-1})\zeta(2n+1)$.
\end{theorem}

\begin{proof}
By Lemma~\ref{lem:P-fourier},
$S_{n,m}=\sum_k c_k\sum_\ell(-1)^{\ell-1}\cos((2\ell-1)\theta_k)(2\ell-1)^{-2n-1}$; the inner
series converges absolutely, so the finite sum over $k$ may be taken inside, giving
$\sum_\ell(-1)^{\ell-1}T_\ell(2\ell-1)^{-2n-1}=\sum_\ell\varepsilon_\ell(2\ell-1)^{-2n-1}$.
Since $\varepsilon_\ell=1$ for $\ell\le2m$,
\[
  \lambda(2n+1)-S_{n,m}=\sum_{\ell>2m}\frac{1-\varepsilon_\ell}{(2\ell-1)^{2n+1}}
  \le2\sum_{\ell>2m}\frac{1}{(2\ell-1)^{2n+1}}
  \le2\int_{2m}^{\infty}\frac{dx}{(2x-1)^{2n+1}}=\frac{(4m-1)^{-2n}}{2n},
\]
and the difference is positive because $\varepsilon_{2m+1}=-1$.
\end{proof}

\begin{remark}[Three forms of $S_{n,m}$]\label{rem:three-forms}
The proof of Theorem~\ref{thm:dct-limit} passes through three expressions for the same number.
\begin{enumerate}
\item \emph{Finite polynomial form} (Definition~\ref{def:Snm}):
$S_{n,m}=\frac1m\sum_{k=1}^{m}P_{2n}(\theta_k)\sec\theta_k$, a finite sum of values of the
polynomial $P_{2n}$ at the nodes $\theta_k$.
\item \emph{Cosine form} (Lemma~\ref{lem:P-fourier}): each $P_{2n}(\theta_k)$ is replaced by its
absolutely convergent cosine series, so that
\[
  S_{n,m}=\sum_{\ell\ge1}\frac{(-1)^{\ell-1}}{(2\ell-1)^{2n+1}}
  \sum_{k=1}^{m}c_k\cos\bigl((2\ell-1)\theta_k\bigr).
\]
\item \emph{Dirichlet form} (Lemma~\ref{lem:alias}): the weighted cosine sums collapse to
$\sum_kc_k\cos((2\ell-1)\theta_k)=(-1)^{\ell-1}\varepsilon_\ell$ with $\varepsilon_\ell=\pm1$, and
all trigonometric terms disappear:
$S_{n,m}=\sum_{\ell\ge1}\varepsilon_\ell\,(2\ell-1)^{-(2n+1)}$.
\end{enumerate}
Thus the cosine series is only an intermediate step; the result of
Theorem~\ref{thm:dct-limit} is a periodic Dirichlet series with block signs.
\end{remark}

\begin{proposition}\label{prop:Anm-field}
$A_{n,m}\in\Q(\omega_{8m})^+$, where $\omega_{8m}=e^{2\pi i/(8m)}$. More precisely
$A_{n,m}=\sum_{k=1}^{m}q_k\,c_k$ with
\[
  q_k=\frac{P_{2n}(\theta_k)}{\pi^{2n+1}}
     =\sum_{r=0}^{n}(-1)^r\frac{|E_{2n-2r}|}{4^{n-r+1}(2n-2r)!}\cdot
      \frac{1}{(2r)!}\Bigl(\frac{2k-1}{4m}\Bigr)^{2r}\in\Q .
\]
\end{proposition}

\begin{proof}
By \eqref{eq:beta-odd} and $\theta_k=\pi\frac{2k-1}{4m}$, each term of $P_{2n}(\theta_k)$ is
a rational multiple of $\pi^{2n+1}$, which gives the formula for $q_k$. Moreover
$\sec\theta_k=2/(\omega+\omega^{-1})$ with $\omega=\omega_{8m}^{2k-1}$, so
$c_k\in\Q(\omega_{8m}+\omega_{8m}^{-1})=\Q(\omega_{8m})^+$.
\end{proof}

\begin{example}
For $n=1$, $q_k=\frac{1}{32}-\frac{1}{8}\bigl(\frac{2k-1}{4m}\bigr)^2$, so
\[
  S_{1,m}=\frac{\pi^3}{32m}\sum_{k=1}^{m}
  \Bigl(1-\Bigl(\frac{2k-1}{2m}\Bigr)^2\Bigr)\sec\frac{(2k-1)\pi}{4m}
  \longrightarrow\frac78\zeta(3).
\]
For $m=1$ this gives $S_{1,1}=\frac{3\sqrt2\,\pi^3}{128}\approx1.0277$, and for $m=41$ it
gives $1.0517845$, compared with $\frac78\zeta(3)=1.0517998$.
\end{example}

\begin{remark}
Theorem~\ref{thm:dct-limit} expresses $S_{n,m}$ exactly as a periodic Dirichlet series in
the odd integers with period $8m$. Its limit $\lambda(2n+1)$ is reached from below with an
error of exact order $m^{-2n}$. Indeed, Theorem~\ref{thm:dct-limit} gives the upper bound, and the
first block of negative signs, $2m+1\le\ell\le4m$, gives the lower bound
\[
  \lambda(2n+1)-S_{n,m}\ \ge\ 2\sum_{\ell=2m+1}^{4m}\frac{1}{(2\ell-1)^{2n+1}}
  \ \ge\ \frac{4m}{(8m-1)^{2n+1}}.
\]
\end{remark}

\subsection{Block-sign periodic Dirichlet series}\label{subsec:block}
The sign pattern of Theorem~\ref{thm:dct-limit} consists of blocks of $2m$ consecutive odd
integers with the same sign. The same method evaluates the series for blocks of any length
$M\ge1$, odd or even, and it explains a family of identities found at the start of this
work.

\begin{definition}\label{def:block}
For $M\ge1$ and odd $j\ge1$ put $g_M(j)=\sgn\sin\frac{\pi j}{2M}$, so that $g_M$ is $+1$ on the
first $M$ odd integers, $-1$ on the next $M$, and so on, with period $4M$. For $n\ge1$ put
\[
  \mathcal S_n(M)=\sum_{j\ \mathrm{odd}}\frac{g_M(j)}{j^{2n+1}}
  =\frac1{1^{2n+1}}+\cdots+\frac1{(2M-1)^{2n+1}}-\frac1{(2M+1)^{2n+1}}-\cdots-\frac1{(4M-1)^{2n+1}}+\cdots .
\]
Let $R_M=\{r\in\Z:|r|<M,\ r\equiv M-1\pmod2\}$, a set of $M$ integers, and let
$\vartheta_r=\frac{r\pi}{2M}$ for $r\in R_M$.
\end{definition}

For $M=2m$ the set $\{\vartheta_r\}$ is $\{\pm\theta_k\}$ and $g_{2m}(2\ell-1)=\varepsilon_\ell$, so
$\mathcal S_n(2m)=S_{n,m}$. For odd $M$ the nodes are $\vartheta_r=\frac{s\pi}{M}$ with $|s|\le\frac{M-1}{2}$.

\begin{lemma}\label{lem:division}
For odd $j=2J+1$ and $\cos\vartheta\ne0$,
\[
  \frac{\cos j\vartheta}{\cos\vartheta}=2\sum_{t=0}^{J}(-1)^t\cos\bigl(2(J-t)\vartheta\bigr)-(-1)^J .
\]
\end{lemma}

\begin{proof}
Multiply the right-hand side by $\cos\vartheta$ and use
$2\cos a\cos\vartheta=\cos(a+\vartheta)+\cos(a-\vartheta)$; the sum telescopes to
$\cos j\vartheta+(-1)^J\cos\vartheta$.
\end{proof}

\begin{lemma}\label{lem:block-alias}
For every odd $j=2J+1\ge1$,
\[
  \frac1M\sum_{r\in R_M}\sec\vartheta_r\cos(j\vartheta_r)=(-1)^J g_M(j).
\]
\end{lemma}

\begin{proof}
Write $r=-(M-1)+2s$ with $0\le s\le M-1$. For an integer $v$,
\[
  \sum_{r\in R_M}e^{2iv\vartheta_r}=e^{-i\pi v(M-1)/M}\sum_{s=0}^{M-1}e^{2\pi ivs/M}
  =\begin{cases}(-1)^{q(M-1)}M,& v=qM,\\ 0,&M\nmid v,\end{cases}
\]
and the same holds for $\sum_r\cos(2v\vartheta_r)$. Apply Lemma~\ref{lem:division} with $t=J-v$ and
sum over $r$; only $v=qM$ with $0\le q\le Q:=\lfloor J/M\rfloor$ contribute, and
$(-1)^{J-qM}(-1)^{q(M-1)}=(-1)^{J-q}$. Hence the left-hand side equals
\[
  (-1)^J\Bigl(2\sum_{q=0}^{Q}(-1)^q-1\Bigr)=(-1)^{J+Q}.
\]
Finally $g_M(2J+1)=(-1)^{\lfloor(2J+1)/(2M)\rfloor}=(-1)^Q$.
\end{proof}

\begin{theorem}\label{thm:block}
For $M\ge1$ and $n\ge1$,
\[
  \mathcal S_n(M)=\frac1M\sum_{r\in R_M}P_{2n}(\vartheta_r)\sec\vartheta_r ,
  \qquad
  0<\lambda(2n+1)-\mathcal S_n(M)\le\frac{(2M-1)^{-2n}}{2n}.
\]
Consequently $\mathcal S_n(M)/\pi^{2n+1}$ is algebraic. It lies in
$F_M:=\Q(\omega_{4M})^+$ if $M$ is even and in $F_M:=\Q(\omega_M)^+$ if $M$ is odd, where
$\omega_N=e^{2\pi i/N}$.
\end{theorem}

\begin{proof}
Since $|\vartheta_r|<\frac{\pi}{2}$, Lemma~\ref{lem:P-fourier} gives
$P_{2n}(\vartheta_r)=\sum_J(-1)^J\cos((2J+1)\vartheta_r)/(2J+1)^{2n+1}$, absolutely
convergent. Multiply by $\frac1M\sec\vartheta_r$, sum over the finite set $R_M$ and apply
Lemma~\ref{lem:block-alias}. The error bound is proved as in Theorem~\ref{thm:dct-limit},
since $g_M(j)=1$ for $j<2M$ and $g_M(2M+1)=-1$. By Lemma~\ref{lem:P-props}(4),
$P_{2n}(\vartheta_r)/\pi^{2n+1}\in\Q$. For even $M$, $r$ is odd and
$\sec\vartheta_r=2/(\omega_{4M}^r+\omega_{4M}^{-r})$; for odd $M$, $r=2s$ and
$\sec\vartheta_r=2/(\omega_{2M}^s+\omega_{2M}^{-s})\in\Q(\omega_{2M})^+=\Q(\omega_M)^+$.
\end{proof}

For $n=1$, $P_2(t)/\pi^3=\frac1{32}-\frac18(t/\pi)^2$, and Theorem~\ref{thm:block} gives the
values in Table~\ref{tab:block}; for example, for $M=8$ it gives
$\frac1{8192}\bigl(63\sec\frac{\pi}{16}+55\sec\frac{3\pi}{16}+39\sec\frac{5\pi}{16}+15\sec\frac{7\pi}{16}\bigr)$,
and $2\cos\frac{\pi}{16}=\sqrt{2+\sqrt{2+\sqrt2}}$, $2\cos\frac{3\pi}{16}=\sqrt{2+\sqrt{2-\sqrt2}}$,
$2\cos\frac{5\pi}{16}=\sqrt{2-\sqrt{2-\sqrt2}}$, $2\cos\frac{7\pi}{16}=\sqrt{2-\sqrt{2+\sqrt2}}$. All entries were
also checked against the series directly. The last row is the limit
$\lambda(3)=\frac78\zeta(3)$; by the error bound of Theorem~\ref{thm:block}, the estimate
$\frac87\mathcal S_1(M)$ of $\zeta(3)$ is accurate to within $\frac{4}{7}(2M-1)^{-2}$. For $M=7$ the value is
$\frac{2184r^2+1288r-2401}{76832}$, where $r=2\cos\frac{2\pi}{7}$ is the root
$\frac{\sqrt[3]{z}+\sqrt[3]{\bar z}-1}{3}$, $z=\frac{7+21\sqrt3\,i}{2}$, of $r^3+r^2-2r-1$; the table entry is this
expression rewritten using $|\sqrt[3]{z}|^2=7$. Any expression
in radicals must use complex cube roots here: a cubic field with three real roots cannot be
reached by real radicals (casus irreducibilis).

\begin{table}[ht]
\centering
\caption{$\mathcal S_1(M)=\sum_{j\ \mathrm{odd}}g_M(j)\,j^{-3}$ (blocks of $M$ signs, period $4M$), and the
estimate $\frac87\mathcal S_1(M)$ of $\zeta(3)$. For $M=7$, $\sqrt[3]{\cdot}$ is the principal cube root.}\label{tab:block}
\footnotesize
\renewcommand{\arraystretch}{2.3}
\begin{tabular}{c|l|l|c|c|c}
\toprule
$M$ & series & $\mathcal S_1(M)/\pi^3$ & $\deg$ & $\mathcal S_1(M)\approx$ & $\zeta(3)\approx\frac87\mathcal S_1$\\
\midrule
$1$ & $1-3^{-3}+\cdots$ & $\dfrac1{32}$ & 1 & $0.96895$ & $1.10737$\\
$2$ & $1+3^{-3}-5^{-3}-\cdots$ & $\dfrac{3\sqrt2}{128}$ & 2 & $1.02772$ & $1.17454$\\
$3$ & $1+3^{-3}+5^{-3}-\cdots$ & $\dfrac{29}{864}$ & 1 & $1.04072$ & $1.18939$\\
$4$ & period $16$ & $\dfrac{\sqrt{274+17\sqrt2}}{512}$ & 4 & $1.04549$ & $1.19484$\\
$5$ & period $20$ & $\dfrac{1+60\sqrt5}{4000}$ & 2 & $1.04773$ & $1.19741$\\
$6$ & period $24$ & $\dfrac{\sqrt2}{1152}+\dfrac{23\sqrt6}{1728}$ & 4 & $1.04897$ & $1.19882$\\
$7$ & period $28$ &
  \begin{tabular}[c]{@{}l@{}}
  $\dfrac{1}{32928}\Biggl(347+104\biggl(\sqrt[3]{\tfrac{7+21\sqrt3\,i}{2}}^{\,2}+\sqrt[3]{\tfrac{7-21\sqrt3\,i}{2}}^{\,2}\biggr)$\\
  $\qquad-24\biggl(\sqrt[3]{\tfrac{7+21\sqrt3\,i}{2}}+\sqrt[3]{\tfrac{7-21\sqrt3\,i}{2}}\biggr)\Biggr)$
  \end{tabular} & 3 & $1.04971$ & $1.19967$\\
$8$ & period $32$ &
  \begin{tabular}[c]{@{}l@{}}
  $\dfrac{1}{4096}\Biggl(\dfrac{63}{\sqrt{2+\sqrt{2+\sqrt2}}}+\dfrac{55}{\sqrt{2+\sqrt{2-\sqrt2}}}$\\
  $\qquad\ +\dfrac{39}{\sqrt{2-\sqrt{2-\sqrt2}}}+\dfrac{15}{\sqrt{2-\sqrt{2+\sqrt2}}}\Biggr)$
  \end{tabular} & 8 & $1.05020$ & $1.20023$\\
\midrule
$\infty$ & $\sum_{j\ \mathrm{odd}}j^{-3}$ & & & $1.05180$ & $\zeta(3)=1.20206$\\
\bottomrule
\end{tabular}
\end{table}

\begin{remark}[Other evaluations]\label{rem:balanzario}
(1) Balanzario \cite{Balanzario} proved that for a $T$-periodic sequence $(g_j)$ with
$g_{T-j}=-g_j$ and $g_T=0$,
\[
  \sum_{j\ge1}\frac{g_j}{j^{2n+1}}=\frac{(-1)^{n+1}(2\pi)^{2n+1}}{2T\,(2n+1)!}
  \sum_{j=1}^{T}\beta_jB_{2n+1}\Bigl(\frac jT\Bigr),
  \qquad \beta_j=\sum_{k=1}^{T}g_k\sin\frac{2\pi jk}{T},
\]
with $B_{2n+1}$ the Bernoulli polynomial. With $T=4M$ and $g=g_M$ one finds
$\beta_j=2\csc\frac{2\pi j}{T}$ for odd $j$ and $\beta_j=0$ for even $j$, which for $n=1$ gives
$\mathcal S_1(M)=\frac{4\pi^3}{3T^4}\sum_{j\ \mathrm{odd},\,j<T/2}j(j-T)(2j-T)\csc\frac{2\pi j}{T}$.
Theorem~\ref{thm:block} expresses the same numbers through secants at the nodes, with
coefficients given by a single polynomial $P_{2n}$.

(2) For $n=1$ there is also the elementary formula
$\sum_jg_j\,j^{-3}=\frac{\pi^3}{2T^3}\sum_{a=1}^{T-1}g_a\cot\frac{\pi a}{T}\csc^2\frac{\pi a}{T}$, valid for
any $T$-periodic $g$ with $g_{T-a}=-g_a$. It follows from
$\sum_{k\ge0}\bigl((k+x)^{-3}-(k+1-x)^{-3}\bigr)=\pi^3\cot(\pi x)\csc^2(\pi x)$, the second
derivative of $\pi\cot\pi x=\sum_{k\in\Z}(k+x)^{-1}$. For example, the Dirichlet character
$\chi_{-3}$ gives $\sum_{k\ge0}\bigl((6k+1)^{-3}-(6k+5)^{-3}\bigr)=\frac{\pi^3}{18\sqrt3}$.

(3) The limit of $\mathcal S_n(M)$ as $M\to\infty$ is $\lambda(2n+1)=(1-2^{-2n-1})\zeta(2n+1)$, not
$\zeta(2n+1)$.

(4) \emph{Consistency with Balanzario's theorem, and why the limit is different.} After the
collapse of Lemma~\ref{lem:alias}, $S_{n,m}=\mathcal S_n(2m)$ is the $T$-periodic Dirichlet
series with $T=8m$ and coefficients $f_j=g_{2m}(j)$ for odd $j$, $f_j=0$ for even $j$. Since
$\sin(2\pi-x)=-\sin x$, we have $f_{T-j}=-f_j$ for $1\le j\le T-1$ and $f_T=0$, so $(f_j)$ is
an \emph{odd} sequence and Balanzario's formula in (1) applies to $S_{n,m}$ for every $n\ge1$.
It gives the same values: for $n=1,2,3$ and $m=1,2,3,5,10$ the two agree to at least $12$
digits. For $m=1$ it is Balanzario's period-$8$ example
\[
  1+\frac1{3^3}-\frac1{5^3}-\frac1{7^3}+\cdots=\frac{3\pi^3}{64\sqrt2}
  =\frac{3\sqrt2\,\pi^3}{128}=S_{1,1}.
\]
In his formula $\beta_j\in\Q(\omega_T)\cap\R$ and $B_{2n+1}(j/T)\in\Q$, which gives an
independent proof of Proposition~\ref{prop:Anm-field}.

Balanzario's theorem also explains the limitation discussed in
Section~\ref{subsec:cannot-tell}. For a periodic sequence $(f_j)$ he evaluates
$\sum_jf_j\,j^{-s}$ in two cases, $s$ even with $(f_j)$ even, and $s$ odd with $(f_j)$ odd,
and lists the remaining cases, among them $s$ odd with $(f_j)$ even, as open. For every finite
$m$ the block-sign sequence above is odd, so each $S_{n,m}$ is evaluable. As $m\to\infty$ the
signs become $+1$ on all odd integers, and the limit
$\lambda(2n+1)=\sum_{j\ \mathrm{odd}}j^{-(2n+1)}$ has the \emph{even} coefficient sequence
$f_j=1$ ($j$ odd), $f_j=0$ ($j$ even). Every approximant lies on the evaluable side of
Balanzario's dichotomy, while the limit lies on the open side.
\end{remark}

\begin{proposition}\label{prop:block-parity}
Let $M$ be even and $\tau=\sigma_{2M-1}\in\Gal(F_M/\Q)$, the automorphism with
$\tau(\omega_{4M}+\omega_{4M}^{-1})=\omega_{4M}^{2M-1}+\omega_{4M}^{-(2M-1)}$. Then
$\tau(\mathcal S_n(M)/\pi^{2n+1})=-\mathcal S_n(M)/\pi^{2n+1}$. Hence the minimal polynomial of
$\mathcal S_n(M)/\pi^{2n+1}$ is even and its trace is $0$. The fixed field of $\tau$ is
$\Q(\omega_{2M})^+$, and if $M\equiv2\pmod 4$ then
$\mathcal S_n(M)/\pi^{2n+1}\in\sqrt2\cdot\Q(\omega_{2M})^+$.
\end{proposition}

\begin{proof}
For odd $r$, $\tau(\sec\vartheta_r)=\sec\bigl((2M-1)\vartheta_r\bigr)=\sec(r\pi-\vartheta_r)=-\sec\vartheta_r$,
and the coefficients $P_{2n}(\vartheta_r)/\pi^{2n+1}$ are rational. The value is nonzero by
Lemma~\ref{lem:P-props}(2), so $\tau$ does not fix it and its conjugates come in pairs
$\pm x$. Since $\tau(\omega_{2M})=\omega_{2M}^{2M-1}=\omega_{2M}^{-1}$, $\tau$ fixes
$\Q(\omega_{2M})^+$, which has index $\varphi(4M)/\varphi(2M)=2$ in $F_M$; as $\tau\ne1$, this is
the fixed field, and the $(-1)$-eigenspace of $\tau$ is $y\,\Q(\omega_{2M})^+$ for any $y$ with
$\tau(y)=-y$. If $M\equiv2\pmod4$, then $2M-1\equiv3\pmod8$ and
$\tau(\sqrt2)=\tau(\omega_8+\omega_8^{-1})=\omega_8^3+\omega_8^{-3}=-\sqrt2$, so one may take $y=\sqrt2$.
\end{proof}

\begin{proposition}[Numerical]\label{prop:block-degree}
For $1\le M\le40$ and $1\le n\le3$, $\deg\bigl(\mathcal S_n(M)/\pi^{2n+1}\bigr)=[F_M:\Q]$, which is
$\frac12\varphi(4M)$ for even $M$, $\frac12\varphi(M)$ for odd $M\ge3$, and $1$ for $M=1$. The
computation counts distinct Galois conjugates using exact rational coefficients and
70-digit arithmetic.
\end{proposition}

In particular, the values are rational multiples of $\pi^{2n+1}$ only for $M=1$ and $M=3$ and
quadratic irrational multiples only for $M=2$ and $M=5$, and the degree is unbounded as $M\to\infty$.
For $M=2p$ these are the numbers $A_{n,p}$ studied in Section~\ref{sec:Anm}.

\section{The integral representation of $\zeta(2n+1)$}\label{sec:intrep}

\subsection{Properties of $P_{2n}$}

\begin{lemma}\label{lem:P-props}
Let $n\ge1$.
\begin{enumerate}
  \item $P_{2n}''=-P_{2n-2}$, and $-P_{2n}'(t)=\int_0^tP_{2n-2}(s)\,ds$.
  \item $P_{2n}$ is strictly decreasing on $[0,\frac{\pi}{2}]$, $P_{2n}(\frac{\pi}{2})=0$, and
        $P_{2n}(t)>0$ for $0\le t<\frac{\pi}{2}$.
  \item $-P_{2n}'(\frac{\pi}{2})=\lambda(2n)$, and the function
        $t\mapsto P_{2n}(t)\sec t$ extends continuously to $[0,\frac{\pi}{2}]$ with value
        $\lambda(2n)$ at $\frac{\pi}{2}$.
  \item $P_{2n}(t)=\dfrac{(-1)^n\pi^{2n+1}}{4\,(2n)!}\,E_{2n}\Bigl(\dfrac12+\dfrac{t}{\pi}\Bigr)$,
        where $E_{2n}(x)$ is the Euler polynomial.
\end{enumerate}
\end{lemma}

\begin{proof}
(1) The first identity was noted in the proof of Lemma~\ref{lem:P-fourier}; the second
follows because $P_{2n}'(0)=0$.

(2) We argue by induction, with $P_0=\frac{\pi}{4}>0$. If $P_{2n-2}>0$ on
$[0,\frac{\pi}{2})$, then by (1) $-P_{2n}'(t)>0$ for $0<t\le\frac{\pi}{2}$, so $P_{2n}$ is
strictly decreasing; since $P_{2n}(\frac{\pi}{2})=0$ by Lemma~\ref{lem:P-fourier}, it is
positive on $[0,\frac{\pi}{2})$.

(3) Differentiating the uniformly convergent series of Lemma~\ref{lem:P-fourier} gives
\[
  -P_{2n}'(t)=\sum_{\ell\ge1}(-1)^{\ell-1}\frac{\sin((2\ell-1)t)}{(2\ell-1)^{2n}},
\]
and at $t=\frac{\pi}{2}$
each term equals $(2\ell-1)^{-2n}$. The limit of $P_{2n}(t)\sec t$ follows from
l'H\^opital's rule.

(4) The Fourier expansion of the Euler polynomials \cite[\S24.8]{DLMF},
\[
  E_{2n}(x)=(-1)^n\frac{4\,(2n)!}{\pi^{2n+1}}\sum_{k\ge0}\frac{\sin((2k+1)\pi x)}{(2k+1)^{2n+1}},
  \qquad 0\le x\le1,
\] evaluated at $x=\frac12+\frac{t}{\pi}$, where
$\sin((2k+1)(\frac{\pi}{2}+t))=(-1)^k\cos((2k+1)t)$, gives the cosine series of
Lemma~\ref{lem:P-fourier}.
\end{proof}

\begin{remark}[Generating function]\label{rem:P-gen}
For $|x|<1$ and real $t$,
\[
  \sum_{n\ge0}P_{2n}(t)\,x^{2n}=\frac{\pi}{4}\sec\frac{\pi x}{2}\,\cos(tx).
\]
Indeed, the double series $\sum_n\sum_r(-1)^r\beta(2n+1-2r)\frac{t^{2r}}{(2r)!}x^{2n}$ converges
absolutely because $0<\beta(s)\le1$, and it factors as $\cos(tx)\sum_{m\ge0}\beta(2m+1)x^{2m}$. Summing
the geometric series in $m$ termwise gives
$\sum_m\beta(2m+1)x^{2m}=\sum_{\ell\ge1}(-1)^{\ell-1}\frac{2\ell-1}{(2\ell-1)^2-x^2}=\frac{\pi}{4}\sec\frac{\pi x}{2}$,
the partial fraction expansion of the secant. At $t=\frac{\pi}{2}$ the right-hand side is
$\frac{\pi}{4}\sec\frac{\pi x}{2}\cos\frac{\pi x}{2}=\frac{\pi}{4}$, which recovers $P_0(\frac{\pi}{2})=\frac{\pi}{4}$ and
$P_{2n}(\frac{\pi}{2})=0$ for $n\ge1$.
\end{remark}

\begin{remark}[A probabilistic form of $P_{2n}$]\label{rem:P-prob}
Let $X$ have the half hyperbolic secant distribution, with density $\sech\frac{\pi x}{2}$ and
distribution function $\frac{2}{\pi}\gd\frac{\pi x}{2}$ on $[0,\infty)$; see
G\'omez-D\'eniz and Sarabia \cite{GomezDenizSarabia}. Expanding
$\sech u=2\sum_{k\ge0}(-1)^ke^{-(2k+1)u}$ gives
$\mathbb{E}[X^a]=2\,\Gamma(1+a)\bigl(\frac{2}{\pi}\bigr)^{a+1}\beta(a+1)$ for $a>-1$, and in
particular $\mathbb{E}[X^{2m}]=|E_{2m}|$, which is \eqref{eq:beta-odd} in probabilistic
form. Since
$\beta(2n+1-2r)=\frac{(\pi/2)^{2n+1-2r}}{2\,(2n-2r)!}\,\mathbb{E}[X^{2n-2r}]$, the definition of
$P_{2n}$ becomes
\[
  P_{2n}(t)=\frac{(\pi/2)^{2n+1}}{2\,(2n)!}\;
  \mathbb{E}\Bigl[\operatorname{Re}\Bigl(X+\frac{2it}{\pi}\Bigr)^{2n}\Bigr].
\]
For $t=\frac{\pi}{2}$ this gives a probabilistic reading of the vanishing
$P_{2n}(\frac{\pi}{2})=0$. The real part of $(X+i)^{2n}$ contains only even powers of $X$, so
$X$ may be replaced by a variable $X_s$ with the symmetric hyperbolic secant density
$\frac12\sech\frac{\pi x}{2}$ on $\R$, whose moment generating function is
$\mathbb{E}[e^{uX_s}]=\sec u$ for $|u|<\frac{\pi}{2}$. Then
$\operatorname{Re}\mathbb{E}[e^{y(X_s+i)}]=\sec y\cos y=1$ for $|y|<\frac{\pi}{2}$, and comparing
coefficients of $y^{2n}$ gives $\operatorname{Re}\mathbb{E}[(X_s+i)^{2n}]=0$ for $n\ge1$. This is
the generating function above, read through the distribution of $X$.
\end{remark}

\begin{lemma}\label{lem:sec-cos}
For $\ell\ge1$ and $0\le t<\frac{\pi}{2}$,
\[
  \Bigl|\frac{\cos((2\ell-1)t)}{\cos t}\Bigr|\le2\ell-1,\qquad
  \int_0^{\pi/2}\frac{\cos((2\ell-1)t)}{\cos t}\,dt=(-1)^{\ell-1}\frac{\pi}{2}.
\]
\end{lemma}

\begin{proof}
Put $u=\frac{\pi}{2}-t$. Then $\cos((2\ell-1)t)=(-1)^{\ell-1}\sin((2\ell-1)u)$ and
$\cos t=\sin u$, and $|\sin(Nu)/\sin u|\le N$ for every integer $N\ge1$. For the integral, the identity
$\frac{\sin((2\ell-1)u)}{\sin u}=1+2\sum_{j=1}^{\ell-1}\cos(2ju)$ shows that
$\int_0^{\pi/2}\frac{\sin((2\ell-1)u)}{\sin u}\,du=\frac{\pi}{2}$.
\end{proof}

\subsection{The main theorem}

\begin{theorem}\label{thm:intrep}
For every $n\ge1$,
\[
  I_n:=\int_0^{\pi/2}P_{2n}(t)\sec t\,dt=\frac{\pi}{2}\,\lambda(2n+1),
\]
and hence
\[
  \zeta(2n+1)=\frac{1}{1-2^{-(2n+1)}}\cdot\frac{2}{\pi}\int_0^{\pi/2}P_{2n}(t)\sec t\,dt .
\]
\end{theorem}

\begin{proof}[First proof (via the DCT)]
By Lemma~\ref{lem:P-props}(3), $f(t)=P_{2n}(t)\sec t$ is continuous on $[0,\frac{\pi}{2}]$.
The nodes $\theta_k$ are the midpoints of the subintervals of length $\frac{\pi}{2m}$, so
\[
  S_{n,m}=\frac1m\sum_{k=1}^{m}f(\theta_k)=\frac{2}{\pi}\cdot\frac{\pi}{2m}\sum_{k=1}^{m}f(\theta_k)
  \longrightarrow\frac{2}{\pi}\int_0^{\pi/2}f(t)\,dt .
\]
By Theorem~\ref{thm:dct-limit}, $S_{n,m}\to\lambda(2n+1)$. Comparing the limits proves the
theorem.
\end{proof}

\begin{proof}[Second proof (direct)]
By Lemmas~\ref{lem:P-fourier} and~\ref{lem:sec-cos}, the series
$P_{2n}(t)\sec t=\sum_\ell(-1)^{\ell-1}\frac{\cos((2\ell-1)t)}{\cos t}(2\ell-1)^{-2n-1}$ is
dominated termwise by $(2\ell-1)^{-2n}$, which is summable for $n\ge1$. Integrating term by
term and using Lemma~\ref{lem:sec-cos} gives
$I_n=\sum_\ell(-1)^{\ell-1}(-1)^{\ell-1}\frac{\pi}{2}(2\ell-1)^{-2n-1}=\frac{\pi}{2}\lambda(2n+1)$.
\end{proof}

\begin{example}\label{ex:intrep-small}
For $n=1,2,3$,
\begin{align*}
  \zeta(3)&=\frac{1}{14}\int_0^{\pi/2}(\pi^2-4t^2)\sec t\,dt,\\
  \zeta(5)&=\frac{32}{31}\cdot\frac{2}{\pi}\int_0^{\pi/2}
           \Bigl[\beta(5)-\beta(3)\frac{t^2}{2!}+\beta(1)\frac{t^4}{4!}\Bigr]\sec t\,dt,\\
  \zeta(7)&=\frac{128}{127}\cdot\frac{2}{\pi}\int_0^{\pi/2}
           \Bigl[\beta(7)-\beta(5)\frac{t^2}{2!}+\beta(3)\frac{t^4}{4!}-\beta(1)\frac{t^6}{6!}\Bigr]
           \sec t\,dt .
\end{align*}
Explicitly, with $\beta(7)=\frac{61\pi^7}{184320}$,
\[
  P_2(t)=\frac{\pi^3}{32}-\frac{\pi}{8}t^2,\quad
  P_4(t)=\frac{5\pi^5}{1536}-\frac{\pi^3}{64}t^2+\frac{\pi}{96}t^4,\quad
  P_6(t)=\frac{61\pi^7}{184320}-\frac{5\pi^5}{3072}t^2+\frac{\pi^3}{768}t^4-\frac{\pi}{2880}t^6 .
\]
Numerically $\int_0^{\pi/2}(\pi^2-4t^2)\sec t\,dt=16.82879664423\ldots=14\,\zeta(3)$.
\end{example}

\begin{remark}[Relation with classical integrals]\label{rem:classical}
The substitution $t=\frac{\pi}{2}-x$ turns $I_n$ into
$\int_0^{\pi/2}P_{2n}(\frac{\pi}{2}-x)\frac{dx}{\sin x}$, an integral of a polynomial divided by
$\sin x$. For $n=1$ this is $\int_0^{\pi/2}\frac{4\pi x-4x^2}{\sin x}\,dx$, and the classical
evaluations $\int_0^{\pi/2}\frac{x}{\sin x}dx=2G$ and
$\int_0^{\pi/2}\frac{x^2}{\sin x}dx=2\pi G-\frac72\zeta(3)$, with $G$ Catalan's constant
\cite{GR}, give $14\zeta(3)$: the two occurrences of $G$ cancel. In general, the vanishing
of $P_{2n}$ at $\frac{\pi}{2}$ is exactly what removes the contributions of $\beta$ at even
integers, which appear in the individual integrals $\int_0^{\pi/2}x^{k}/\sin x\,dx$.
Theorem~\ref{thm:intrep} is therefore closely related to classical identities, and we
make no claim of priority for it; its role here is that of the limit of the
cyclotomic approximants $A_{n,m}$. Its structure is studied in Part~II \cite{WeiII} through
the Euler--secant moment constants.
\end{remark}

\begin{remark}[Where $\zeta(2n+1)$ enters, and the family in $s$]\label{rem:P-family}
We collect several further links between the polynomials $P_{2n}$ on $[0,\frac{\pi}{2}]$ and
the Riemann zeta function on $\C\setminus\{1\}$.

(1) \emph{Point values carry only powers of $\pi$.} By Lemma~\ref{lem:P-props}(4),
$P_{2n}(t)\in\pi^{2n+1}\,\Q[t/\pi]$, and $P_{2n}(t)\in\pi^{2n+1}\Q$ whenever $t/\pi\in\Q$. Hence no
collection of values of $P_{2n}$ (even an infinite one with an accumulation point, which
determines $P_{2n}$ by the identity theorem) contains information about $\zeta(2n+1)$ beyond
powers of $\pi$. The odd zeta value appears only through the integral of
Theorem~\ref{thm:intrep}: it is the period obtained by integrating a polynomial with
coefficients in $\pi^{2n+1}\Q$ against the weight $\sec t$, which has a pole at $\frac{\pi}{2}$.

(2) \emph{Hurwitz zeta values at $s=-2n$.} Since
$E_m(x)=2^{m+1}\bigl[\zeta(-m,\tfrac{x}{2})-\zeta(-m,\tfrac{x+1}{2})\bigr]$ \cite[\S\S24.4, 25.11]{DLMF},
Lemma~\ref{lem:P-props}(4) reads
\[
  P_{2n}(t)=\frac{(-1)^n(2\pi)^{2n+1}}{4\,(2n)!}\Bigl[\zeta\bigl(-2n,\tfrac{x}{2}\bigr)
  -\zeta\bigl(-2n,\tfrac{x+1}{2}\bigr)\Bigr],\qquad x=\frac12+\frac{t}{\pi}.
\]
Thus $P_{2n}$ is defined by a Dirichlet series at $s=2n+1$ (Lemma~\ref{lem:P-fourier}) and is
equal to Hurwitz zeta values at $1-s=-2n$; the equality of the two forms is an instance of
the Hurwitz functional equation. This is the mechanism that expresses $\zeta(2n)$ through
Bernoulli numbers, and it explains why the polynomial side never reaches $\zeta(2n+1)$.

(3) \emph{The Bernoulli analogue.} The substitution $t=\pi x-\frac{\pi}{2}$ and the symmetry
$E_{2n}(1-x)=E_{2n}(x)$ turn Theorem~\ref{thm:intrep} into
\[
  \bigl(1-2^{-2n-1}\bigr)\zeta(2n+1)=\frac{(-1)^n\pi^{2n+1}}{4\,(2n)!}\int_0^1E_{2n}(x)\csc(\pi x)\,dx ,
\]
the integrand being continuous because $E_{2n}(0)=E_{2n}(1)=0$. This is the Euler-polynomial
counterpart of the classical identity
\[
  \zeta(2n+1)=\frac{(-1)^{n+1}(2\pi)^{2n+1}}{2\,(2n+1)!}\int_0^1B_{2n+1}(x)\cot(\pi x)\,dx .
\]
The latter follows from the Fourier expansion \cite[\S24.8]{DLMF}
\[
  B_{2n+1}(x)=\frac{2(-1)^{n+1}(2n+1)!}{(2\pi)^{2n+1}}\sum_{k\ge1}\frac{\sin(2\pi kx)}{k^{2n+1}},
  \qquad 0\le x\le1,
\]
and $\int_0^1\sin(2\pi kx)\cot(\pi x)\,dx=1$ for $k\ge1$. In both identities a
polynomial with rational coefficients is integrated against a trigonometric kernel with a
pole, and the result is an odd zeta value.

(4) \emph{The family in $s$.} For $\operatorname{Re}s>0$ put
\[
  P_{[s]}(t)=\sum_{k\ge0}(-1)^k\frac{\cos((2k+1)t)}{(2k+1)^s}=\sum_{m\ge1}\chi_4(m)\frac{\cos(mt)}{m^s},
\]
with $\chi_4$ the non-principal character modulo $4$; the brackets avoid a clash with the
index $2n$, and $P_{[2n+1]}=P_{2n}$. Writing
$\cos(mt)$ through $e^{\pm imt}$ and splitting $m$ modulo $4$ gives
$\sum_m\chi_4(m)e^{imt}m^{-s}=4^{-s}\bigl[e^{it}\Phi(e^{4it},s,\tfrac14)-e^{3it}\Phi(e^{4it},s,\tfrac34)\bigr]$,
with $\Phi$ the Lerch transcendent, which is entire in $s$ for $|z|=1$, $z\ne1$
\cite[\S25.14]{DLMF}. For $t\in\{0,\frac{\pi}{2}\}$ one has $e^{4it}=1$, but then the combination
equals $\beta(s)$ and $0$, respectively. Hence $s\mapsto P_{[s]}(t)$ is entire for every
$t\in[0,\frac{\pi}{2}]$, and:
\begin{enumerate}[label=(\alph*)]
  \item $P_{[s]}(0)=\beta(s)$ and $P_{[s]}(\frac{\pi}{2})=0$ for all $s\in\C$;
  \item for $\operatorname{Re}s>2$,
        \[
          \int_0^{\pi/2}P_{[s]}(t)\sec t\,dt=\frac{\pi}{2}\,\lambda(s)=\frac{\pi}{2}\,(1-2^{-s})\,\zeta(s),
        \]
        by termwise integration exactly as in the second proof of Theorem~\ref{thm:intrep}
        (the termwise bound of Lemma~\ref{lem:sec-cos} gives the majorant
        $\sum_\ell(2\ell-1)^{1-\operatorname{Re}s}$). The right-hand side continues to
        $\C\setminus\{1\}$, so the single function $(s,t)\mapsto P_{[s]}(t)$ on
        $\C\times[0,\frac{\pi}{2}]$ carries both $\beta(s)$, as its value at $t=0$, and
        $\lambda(s)$, through its secant moment.
  \item $P_{[s]}$ is a polynomial in $t$ on $[0,\frac{\pi}{2}]$ when $s$ is a positive odd integer,
        but not when $s=2j$ is a positive even integer: differentiating $2j-1$ times and putting
        $u=\frac{\pi}{2}-t$ gives $\pm\sum_{k\ge0}\frac{\cos((2k+1)u)}{2k+1}=\mp\frac12\log\tan\frac{u}{2}$,
        which is unbounded as $t\to\frac{\pi}{2}$. Because $\chi_4$ is odd,
        the roles of odd and even arguments are reversed compared with $\zeta$: here the odd
        members are elementary, which is why $\beta(2n+1)\in\pi^{2n+1}\Q$, and the odd zeta value
        has to come from the secant moment in~(b).
\end{enumerate}
The recurrence $P_{2n}''=-P_{2n-2}$ of Lemma~\ref{lem:P-props}(1) is the relation
$\frac{d^2}{dt^2}P_{[s]}=-P_{[s-2]}$ (termwise, for $\operatorname{Re}s>3$) at $s=2n+1$, and the generating function of
Remark~\ref{rem:P-gen}, integrated against $\sec t$ term by term, generates the values
$\lambda(2n+1)$. In short, arithmetic questions about $\zeta(2n+1)$ in this setting are
questions about the period $\int_0^1E_{2n}(x)\csc(\pi x)\,dx$, not about values of $P_{2n}$.
\end{remark}

\begin{remark}
The improper integral $I_1=\int_0^{\pi/2}(\pi^2-4t^2)\sec t\,dt$ converges because its
integrand is bounded, but it cannot be split as $\pi^2\int\sec-4\int t^2\sec$, since both integrals
diverge logarithmically. In Part~II \cite{WeiII} these divergences are packaged in a
convergent way by the Euler--secant moment constants
$C_r=\int_0^{\pi/2}\bigl(t^{2r}-(\frac{\pi}{2})^{2r}\bigr)\sec t\,dt$.
\end{remark}

\section{Arithmetic of the approximants}\label{sec:Anm}

Throughout this section $p$ is an odd prime, $\omega=\omega_{8p}=e^{2\pi i/(8p)}$,
\[
  K_p=\Q(\omega)^+=\Q(\omega+\omega^{-1}),\qquad [K_p:\Q]=\frac{\varphi(8p)}{2}=2(p-1),
\]
and $c_k=\frac1p\sec\theta_k$ with $\theta_k=\frac{(2k-1)\pi}{4p}$, $1\le k\le p$. The index
$k_0=\frac{p+1}{2}$ gives $\theta_{k_0}=\frac{\pi}{4}$, and we call $c_{k_0}=\frac{\sqrt2}{p}$ the
\emph{middle weight}. The Galois group $\Gal(K_p/\Q)$ is identified with
$(\Z/8p\Z)^\times/\{\pm1\}$, the class of $a$ acting by $\sigma_a(\omega+\omega^{-1})=\omega^a+\omega^{-a}$.

\subsection{Degrees and heights of the weights}

\begin{theorem}\label{thm:ck}
\begin{enumerate}
  \item The Galois orbit of $p\,c_1=\sec\frac{\pi}{4p}$ is $\{\pm p\,c_k: k\ne k_0\}$, a set of
        $2(p-1)$ elements, and $\sigma_a(c_{k_0})=\chi_8(a)\,c_{k_0}$.
  \item For $k\ne k_0$ the stabilizer of $c_k$ in $\Gal(K_p/\Q)$ is trivial, so $\deg c_k=2(p-1)$ and
        $K_p=\Q(c_k)$. The stabilizer of $c_{k_0}=\frac{\sqrt2}{p}$ is $\Gal(K_p/\Q(\sqrt2))$, of index
        $2$, so $\deg c_{k_0}=2$.
  \item For $k\ne k_0$, $p\,c_k=\sec\theta_k$ is twice a unit, and
        \[
          h(c_k)=\log p+\frac{1}{p-1}\log\frac{\csc\frac{\pi}{4p}}{p}
                =\log p+\frac{\log(4/\pi)}{p-1}+\frac{\vartheta_p}{p-1},\qquad
          0<\vartheta_p<\frac{\pi^2}{80p^2}.
        \]
        For the middle weight, $h(c_{k_0})=\log p$.
\end{enumerate}
\end{theorem}

\begin{proof}
Let $G=\Gal(K_p/\Q)=\{\sigma_a:a\in(\Z/8p\Z)^\times/\{\pm1\}\}$, so that
$\sigma_a(\cos\frac{2\pi x}{8p})=\cos\frac{2\pi ax}{8p}$ for every integer $x$, and
$\theta_k=\frac{2\pi(2k-1)}{8p}$.

(1) The conjugates of $\sec\frac{\pi}{4p}$ are $\sec\frac{a\pi}{4p}$ with $a$ odd, $p\nmid a$, and
$0<a<4p$. For $a<2p$ this is $p\,c_{(a+1)/2}$; for $2p<a<4p$, write $a=4p-b$; then
$\sec\frac{a\pi}{4p}=-\sec\frac{b\pi}{4p}=-p\,c_{(b+1)/2}$. These $2(p-1)$ numbers are distinct, because
$\sec$ is injective on $(0,\frac\pi2)$ and positive there. For the middle weight,
$\sigma_a(\sqrt2)=\sigma_a(2\cos\frac{\pi}{4})=2\cos\frac{a\pi}{4}=\chi_8(a)\sqrt2$.

(2) Put $x=2k-1$. Since $K_p/\Q$ is Galois, $\deg c_k=|G|/|\mathrm{Stab}(c_k)|$, and $\sigma_a$ fixes $c_k$
if and only if $\cos\frac{2\pi ax}{8p}=\cos\frac{2\pi x}{8p}$, that is, $ax\equiv\pm x\pmod{8p}$. For
$k\ne k_0$ we have $\gcd(x,8p)=1$, so this means $a\equiv\pm1$, and the stabilizer is trivial; hence
$\deg c_k=|G|=2(p-1)$ and $\Q(c_k)=K_p$. For $k=k_0$, $x=p$ and the condition becomes
$a\equiv\pm1\pmod8$; these $a$ form a subgroup of index $2$ in $G$, the stabilizer of $\sqrt2$. This
is also a special case of Lehmer's theorem \cite{Lehmer} that $\cos\frac{2\pi a}{N}$ has degree
$\varphi(N)/2$ when $\gcd(a,N)=1$.

(3) With $\eta=\omega_{8p}^{x}$, $2\cos\theta_k=\eta^{-1}(1+\eta^2)$ and
$1+\eta^2=(1-\eta^4)/(1-\eta^2)$, where $\eta^2,\eta^4$ have orders $4p$ and $2p$, which are not prime
powers. Hence $2\cos\theta_k$ is a unit \cite[Prop.~2.8]{Washington}, and $\sec\theta_k=2u$ with $u$ a
unit. The minimal polynomial $f$ of $\sec\theta_k$ is monic in $\Z[x]$ of degree $D=2(p-1)$, with
constant term $\pm N(\sec\theta_k)=\pm2^{D}$. Hence $f(px)$ is an integer polynomial with root $c_k$, leading coefficient $p^D$ and
constant term $\pm2^D$; it is primitive because $\gcd(p^D,2^D)=1$. By the Mahler measure formula \cite[\S1.6]{BombieriGubler}
\[
  h(c_k)=\log p+\frac1D\sum_{\sigma\in G}\log^+\bigl|\sigma(c_k)\bigr|
        =\log p+\frac{1}{p-1}\sum_{j\ne k_0}\log^+\frac{\sec\theta_j}{p},
\]
using the orbit in (1). Now $\sec\theta_p=\csc\frac{\pi}{4p}>\frac{4p}{\pi}>p$, while for $j\le p-1$,
$\sec\theta_j\le\csc\frac{3\pi}{4p}\le\frac{2p}{3}<p$ by $\sin y\ge\frac{2y}{\pi}$. So only $j=p$ contributes,
which gives the formula. With $y=\frac{\pi}{4p}\le\frac{\pi}{12}$ we have
$\frac{\csc y}{p}=\frac4\pi\cdot\frac{y}{\sin y}$ and $1<\frac{y}{\sin y}<1+\frac{y^2}{5}$, so
$\vartheta_p=\log\frac{y}{\sin y}\in\bigl(0,\frac{y^2}{5}\bigr)$. For the middle weight, the conjugates $\pm\sqrt2/p$ have absolute value less than $1$,
and $\sqrt2/p$ is a root of the primitive polynomial $p^2x^2-2$, so $h(c_{k_0})=\frac12\log p^2=\log p$.
\end{proof}

\begin{remark}
For general $m$, $c_k\in\Q(\omega_{8m})^+$ and $\deg c_k=\varphi(8m/d)/2$ with
$d=\gcd(2k-1,m)$, by the same argument. Taking $m=p$ prime makes all but one weight
generate the full field $K_p$, which is why the prime case is singled out.
\end{remark}

\subsection{Linear relations among the weights}

\begin{lemma}\label{lem:rank}
Let $L$ be a number field of degree $d$ with complex embeddings $\tau_1,\dots,\tau_d$, and let
$x_1,\dots,x_s\in L$. Then $\dim_{\Q}\operatorname{span}_{\Q}\{x_1,\dots,x_s\}$ equals the rank over $\C$ of
the $s\times d$ matrix $\bigl(\tau_j(x_i)\bigr)$.
\end{lemma}

\begin{proof}
If $\omega_1,\dots,\omega_d$ is a $\Q$-basis of $L$, the matrix $(\tau_j(\omega_l))$ is invertible,
since its squared determinant is the discriminant of the basis. Writing $x_i=\sum_l a_{il}\omega_l$
with $a_{il}\in\Q$, we get $(\tau_j(x_i))=(a_{il})(\tau_j(\omega_l))$, so both matrices have the
rank of $(a_{il})$, which is the $\Q$-dimension of the span.
\end{proof}

\begin{theorem}\label{thm:span}
Let $p$ be an odd prime and $\chi_8$ the character of $\Q(\sqrt2)$, so $\chi_8(a)=1$ for
$a\equiv\pm1\pmod8$ and $\chi_8(a)=-1$ for $a\equiv\pm3\pmod8$; note $\chi_8(2k-1)=(-1)^{\lfloor k/2\rfloor}$.
\begin{enumerate}
  \item $\displaystyle\sum_{k=1}^{p}\chi_8(2k-1)\sec\theta_k=(-1)^{\frac{p-1}{2}}\sqrt2\,p$; equivalently
  \[
    \sum_{k\ne k_0}\chi_8(2k-1)\,c_k=v_p\,c_{k_0},\qquad
    v_p=(-1)^{\frac{p-1}{2}}p-\chi_8(p)\ne0 .
  \]
  \item The $p-1$ non-middle weights $c_k$, $k\ne k_0$, are linearly independent over $\Q$.
  \item Consequently $\dim_\Q\operatorname{span}\{c_1,\dots,c_p\}=p-1$, the relation in~(1) is the
        only one up to scaling, and $\operatorname{span}_\Q\{c_k\}=\sqrt2\cdot\Q(\omega_{4p})^+$.
\end{enumerate}
\end{theorem}

\begin{proof}
(1) Apply Lemma~\ref{lem:block-alias} with $M=2p$, whose nodes are $\pm\theta_k$, and $j=p$. Then
$J=\frac{p-1}{2}$ and $g_{2p}(p)=1$, so $\frac1p\sum_k\sec\theta_k\cos(p\theta_k)=(-1)^{(p-1)/2}$.
Since $\cos(p\theta_k)=\cos\frac{(2k-1)\pi}{4}=\frac{\sqrt2}{2}\chi_8(2k-1)$, the first identity follows.
Separating $k=k_0$, where $\chi_8(p)\sec\frac{\pi}{4}=\chi_8(p)\sqrt2$, and dividing by $p$ gives the
second, with $c_{k_0}=\sqrt2/p$. Since $|v_p|\ge p-1$, $v_p\ne0$.

(2) Put $N=8p$, $\zeta=e^{2\pi i/N}$, and $\alpha_a=\sec\frac{a\pi}{4p}=\frac{2}{\zeta^a+\zeta^{-a}}$ for
$a\in(\Z/N\Z)^\times$, so that $\sigma_c(\alpha_a)=\alpha_{ac}$ and $p\,c_k=\alpha_{2k-1}$. Let
$H=\{\pm1,\pm(4p-1)\}$ and let $\epsilon:H\to\{\pm1\}$ have kernel $\{\pm1\}$. Since
$\cos(a\pi-x)=-\cos x$ for odd $a$, we have $\alpha_{ha}=\epsilon(h)\alpha_a$. For $k\ne k_0$ the
numbers $m_k=2k-1$ are prime to $N$, and the $H$-orbit $\{m_k,4p\pm m_k,8p-m_k\}$ meets $(0,2p)$
only in $m_k$; as $|(\Z/N\Z)^\times/H|=p-1$, the $m_k$ represent the cosets of $H$.

Suppose $\sum_{k\ne k_0}x_k\alpha_{m_k}=0$ with $x_k\in\Q$. Define $\tilde x$ on $(\Z/N\Z)^\times$ by
$\tilde x(hm_k)=\epsilon(h)x_k$. Then $\sum_a\tilde x(a)\alpha_a=4\sum_kx_k\alpha_{m_k}=0$; applying
$\sigma_c$ gives $\sum_b\tilde x(bc^{-1})\alpha_b=0$ for all $c$. Multiplying by $\psi(c)$ for a
Dirichlet character $\psi$ modulo $N$ and summing over $c$ gives
\[
  \hat x(\psi)\,\Sigma(\psi)=0,\qquad
  \hat x(\psi)=\sum_e\overline{\psi}(e)\tilde x(e),\quad \Sigma(\psi)=\sum_a\psi(a)\alpha_a .
\]
Replacing $e$ by $he$ shows $\hat x(\psi)=\overline{\psi}(h)\epsilon(h)\hat x(\psi)$, so $\hat x(\psi)=0$
unless $\psi|_H=\epsilon$, that is, unless $\psi(-1)=1$ and $\psi(4p-1)=-1$. By Fourier inversion it
suffices to show $\Sigma(\psi)\ne0$ for these $\psi$.

For odd $a$, $\omega=\zeta^{2a}$ satisfies $\omega^{2p}=-1$, so
$\frac{2}{1+\omega}=\sum_{i=0}^{2p-1}(-\omega)^i$ and
\[
  \alpha_a=\frac{2\zeta^a}{1+\zeta^{2a}}=\sum_{b\in B}\chi_{-4}(b)\zeta^{ab},\qquad
  B=\{b\ \text{odd}:0<b<4p\},
\]
where $\chi_{-4}$ is the nontrivial character modulo $4$. Hence
$\Sigma(\psi)=\sum_{b\in B}\chi_{-4}(b)\tau_b(\psi)$ with $\tau_b(\psi)=\sum_a\psi(a)\zeta^{ab}$.
Write $\psi=\psi_8\psi_p$. Since $4p-1\equiv3\pmod8$ and $\equiv-1\pmod p$, the two conditions give
$\psi_8(7)\psi_8(3)=-1$, that is, $\psi_8(5)=-1$, so $\psi_8\in\{\chi_8,\chi_{-8}\}$ has conductor $8$.

\emph{Case $\psi_p\ne1$.} Then $\psi$ is primitive, so
$\tau_b(\psi)=\overline{\psi}(b)\tau(\psi)$ with $\tau(\psi)\ne0$. Hence
\[
  \Sigma(\psi)=\tau(\psi)\sum_{0<b<N/2}\lambda(b),\qquad \lambda=\chi_{-4}\overline{\psi},
\]
and $\lambda$ is a primitive odd character modulo $N$. For odd $b$, $b+4p\equiv5b\pmod 8$ and
$\lambda_8(5)=-1$, so $\lambda(b+N/2)=-\lambda(b)$. Pairing $b$ with $b+N/2$ in
$NB_{1,\lambda}=\sum_{b=1}^{N}b\lambda(b)$ gives $\sum_{0<b<N/2}\lambda(b)=-2B_{1,\lambda}$, and
$B_{1,\lambda}\ne0$ for odd primitive $\lambda$ because $L(1,\overline\lambda)\ne0$
\cite[Thm.~4.9]{Washington}. Hence $\Sigma(\psi)\ne0$.

\emph{Case $\psi_p=1$.} Then $\psi_8(7)=\psi_p(-1)=1$, so $\psi=\chi_8$, which is imprimitive modulo $N$.
Splitting the sum over $a$ by the Chinese remainder theorem, with $1=up+8v$, gives
$\tau_b(\chi_8)=\chi_8(ub)\,\tau(\chi_8)\,c_p(vb)$, where $\tau(\chi_8)=2\sqrt2$ and the Ramanujan
sum $c_p(vb)$ is $-1$ if $p\nmid b$ and $p-1$ if $p\mid b$. With $\chi_{-4}\chi_8=\chi_{-8}$,
\[
  \Sigma(\chi_8)=2\sqrt2\,\chi_8(u)\Bigl(-\sum_{b\in B}\chi_{-8}(b)+p\sum_{b\in B,\,p\mid b}\chi_{-8}(b)\Bigr)
  =4\sqrt2\,\chi_8(u)\bigl(p\,\chi_{-8}(p)-1\bigr)\ne0,
\]
since $B$ consists of $\frac{p-1}{2}$ full periods of $\chi_{-8}$ followed by $b\equiv1,3\pmod8$, and the
odd multiples of $p$ below $4p$ are $p$ and $3p$.

(3) By (1) and (2) the span has dimension $p-1$ with basis the non-middle weights. Let
$\tau=\sigma_{4p-1}$. Then $\tau(p\,c_k)=\sec((2k-1)\pi-\theta_k)=-p\,c_k$ for all $k$, so the span lies
in the $(-1)$-eigenspace of $\tau$ on $K_p$. As in Proposition~\ref{prop:block-parity} (with $M=2p$),
this eigenspace is $\sqrt2\cdot\Q(\omega_{4p})^+$, of dimension $p-1$, so the two coincide.
\end{proof}

\begin{remark}\label{rem:trace}
The relation in Theorem~\ref{thm:span}(1) is a trace: the orbit of $\sec\frac{\pi}{4p}$ under
$\Gal(K_p/\Q(\sqrt2))=\{\sigma_a:a\equiv\pm1\pmod8\}$ is $\{\chi_8(2k-1)\sec\theta_k:k\ne k_0\}$, so
$\Tr_{K_p/\Q(\sqrt2)}\bigl(\sec\frac{\pi}{4p}\bigr)=v_p\sqrt2$. Part~(2) is equivalent to the
non-vanishing of $B_{1,\lambda}$ for the odd characters $\lambda=\chi_{-4}\overline\psi$ above, so its
depth is that of $L(1,\chi)\ne0$. This mechanism goes back to Chowla, who showed that the
values $\cot\frac{\pi a}{p}$, $1\le a\le\frac{p-1}{2}$, are linearly independent over $\Q$ because
$L(1,\chi)\ne0$ for odd $\chi$ \cite{Chowla}; Okada extended this to derivatives of the
cotangent \cite{Okada}. For the general theory of linear relations among values of
trigonometric functions at rational multiples of $\pi$, see Girstmair
\cite{Girstmair,Girstmair97}, whose character coordinates are the sums $\Sigma(\psi)$ used above.
\end{remark}

\begin{table}[ht]
\centering
\caption{The coefficient $v_p=(-1)^{(p-1)/2}p-\chi_8(p)$ of Theorem~\ref{thm:span}.}\label{tab:vp}
\small
\begin{tabular}{c|ccccccccccccccc}
\toprule
$p$ & 3 & 5 & 7 & 11 & 13 & 17 & 19 & 23 & 29 & 31 & 37 & 41 & 43 & 47 & 53\\
$v_p$ & $-2$ & 6 & $-8$ & $-10$ & 14 & 16 & $-18$ & $-24$ & 30 & $-32$ & 38 & 40 & $-42$ & $-48$ & 54\\
\bottomrule
\end{tabular}
\end{table}

\subsection{Degree of $A_{n,p}$}
By Proposition~\ref{prop:Anm-field}, $A_{n,p}=\sum_kq_kc_k\in K_p$ with $q_k\in\Q$, so
$\deg A_{n,p}=[K_p:\Q]/|\mathrm{Stab}(A_{n,p})|$, where $\mathrm{Stab}$ is the stabilizer in
$G=\Gal(K_p/\Q)$. We show that the stabilizer is trivial.

\begin{proposition}\label{prop:Anp-parity}
For $n,m\ge1$, $A_{n,m}>0$, and the automorphism $\tau=\sigma_{4m-1}$ of $\Q(\omega_{8m})^+$ satisfies
$\tau(A_{n,m})=-A_{n,m}$. Hence the trace of $A_{n,m}$ is $0$, its minimal polynomial is even, and
$\tau$ does not fix $A_{n,m}$. For $m=p$ prime, $A_{n,p}\in\sqrt2\cdot\Q(\omega_{4p})^+$.
\end{proposition}

\begin{proof}
This is Proposition~\ref{prop:block-parity} with $M=2m$; positivity holds because
$q_k=P_{2n}(\theta_k)/\pi^{2n+1}>0$ and $c_k>0$. The last statement is
Proposition~\ref{prop:block-parity} with $M=2p\equiv2\pmod4$.
\end{proof}

Let $I=\{k:k\ne k_0\}$. By Theorem~\ref{thm:span},
\[
  A_{n,p}=\sum_{k\in I}r_kc_k,\qquad r_k=q_k+\chi_8(2k-1)\frac{q_{k_0}}{v_p},
\]
and these coordinates are unique. Every element of $G$ is $\sigma_b$ or $\tau\sigma_b$ for a unique odd
$b$ with $1\le b<2p$, $p\nmid b$ (these $b$ represent $(\Z/8p\Z)^\times/H$, see the proof of
Theorem~\ref{thm:span}). For $j\in I$ reduce $b(2j-1)$ modulo $8p$ and then move it into $(0,2p)$ by
$x\mapsto 8p-x$ and $x\mapsto4p-x$; this gives $\sigma_b(c_j)=\eta_b(j)\,c_{\pi_b(j)}$ with a
permutation $\pi_b$ of $I$ and signs $\eta_b(j)$. In particular, if $b(2j-1)<2p$ then
$\eta_b(j)=1$ and $2\pi_b(j)-1=b(2j-1)$.

\begin{lemma}\label{lem:stab}
Let $\varepsilon\in\{\pm1\}$. Then $\sigma_b(A_{n,p})=\varepsilon A_{n,p}$ if and only if
$\eta_b(j)\,r_j=\varepsilon\,r_{\pi_b(j)}$ for all $j\in I$. The stabilizer of $A_{n,p}$ is trivial if and
only if this system has no solution with $(b,\varepsilon)\ne(1,1)$.
\end{lemma}

\begin{proof}
The first statement compares coefficients of $c_{\pi_b(j)}$, using uniqueness. Since
$\tau(A_{n,p})=-A_{n,p}$ and $\tau$ commutes with $\sigma_b$, $\tau\sigma_b$ fixes $A_{n,p}$ if and only if
$\sigma_b(A_{n,p})=-A_{n,p}$. Finally $\sigma_1$ is the identity and $\tau\sigma_1=\tau$.
\end{proof}

\begin{theorem}\label{thm:deg-full}
For every $n\ge1$ and every odd prime $p$, $\deg A_{n,p}=2(p-1)$; that is,
$\Q(A_{n,p})=\Q(\omega_{8p})^+$.
\end{theorem}

\begin{proof}
Put $s=2n+1$ and $\delta=q_{k_0}/|v_p|$, so that $|r_k-q_k|\le\delta$ for all $k$. Since
$\cos\frac{(2\ell-1)\pi}{4}=\frac{\sqrt2}{2}\chi_8(2\ell-1)$, Lemma~\ref{lem:P-fourier} gives
$\pi^{s}q_{k_0}=P_{2n}(\frac{\pi}{4})=\frac{\sqrt2}{2}L(s,\chi_{-8})\le\frac{\sqrt2}{2}(1+3^{-s})<0.734$,
the inequality holding because the terms of $L(s,\chi_{-8})$ after the first two can be grouped as
$-(5^{-s}+7^{-s}-9^{-s}-11^{-s})-\cdots$ with each group positive. By Lemma~\ref{lem:stab} we
must show that for each odd $b$, $1\le b<2p$, $p\nmid b$, and each $\varepsilon$, with
$(b,\varepsilon)\ne(1,1)$, some equation $\eta_b(j)r_j=\varepsilon r_{\pi_b(j)}$ fails. For $b=1$ and
$\varepsilon=-1$ this would say $r_j=-r_j$ for all $j$, that is, $A_{n,p}=0$, which is false. Let $b\ge3$.

\emph{Choice of $j$.} If $b\ge p/2$, put $m=b$. Otherwise the odd multiples of $b$ are spaced
$2b<p$ apart, so one of them, $m$, lies in $[\frac p2,\frac{3p}{2})$. In both cases $m=b(2j-1)$ with
$2j-1=m/b<\frac p2$, so $j\in I$; moreover $m<2p$ and $p\nmid m$, so $\eta_b(j)=1$ and
$d:=\pi_b(j)$ satisfies $2d-1=m$. Put $t=\theta_d=\frac{m\pi}{4p}$ and $u=\theta_j=t/b$. Then
$u<\frac{\pi}{8}$ and, if $b<p/2$, $\frac{\pi}{8}\le t<\frac{3\pi}{8}$.

\emph{The case $\varepsilon=-1$.} The equation reads $r_j+r_d=0$, so $q_j+q_d\le2\delta$. But
$q_j>q_{k_0}\ge2\delta$, because $u<\frac{\pi}{4}$, $P_{2n}$ is decreasing and $|v_p|\ge2$. This is
a contradiction, for every $p$.

\emph{The case $\varepsilon=1$ and $p\ge37$.} The equation reads $r_j=r_d$, so
$P_{2n}(u)-P_{2n}(t)=\pi^s(q_j-q_d)\le2\pi^s\delta<\frac{1.468}{p-1}$. On the other hand, by
Lemma~\ref{lem:P-props}, $-P_{2n}'(x)=\int_0^xP_{2n-2}$, and since $P_{2n-2}$ is nonincreasing, its mean
over $[0,x]$ is at least its mean $\frac2\pi\lambda(2n)$ over $[0,\frac\pi2]$; hence
$-P'_{2n}(x)\ge\frac2\pi\lambda(2n)x$ and
\[
  P_{2n}(u)-P_{2n}(t)\ \ge\ \frac{\lambda(2n)}{\pi}(t^2-u^2)\ \ge\ \frac{\lambda(2n)}{\pi}\cdot\frac89\,t^2 .
\]
If $b<p/2$, then $t\ge\frac\pi8$ and the right-hand side is at least $\frac{\pi\lambda(2n)}{72}>\frac{\pi}{72}$. If
$b\ge p/2$, then $t=\frac{b\pi}{4p}\ge\frac\pi8$ as well. So $\frac{\pi}{72}<\frac{1.468}{p-1}$, that is,
$p<35$, a contradiction.

\emph{The case $\varepsilon=1$ and $5\le p\le31$.} Write
$\pi^s\bigl(r_j-r_d\bigr)=\sum_{\ell\ge1}(-1)^{\ell-1}e_\ell\,(2\ell-1)^{-s}$, where, by Lemma~\ref{lem:P-fourier},
\[
  e_\ell=\cos\bigl((2\ell-1)\theta_j\bigr)-\cos\bigl((2\ell-1)\theta_d\bigr)
        +\bigl(\chi_8(2j-1)-\chi_8(2d-1)\bigr)\frac{\cos((2\ell-1)\pi/4)}{v_p},
\]
here for an arbitrary $j\in I$ with $\eta_b(j)=1$ (and similarly with a sign when $\eta_b(j)=-1$).
Since $|e_\ell|\le2(1+|v_p|^{-1})\le\frac52$ and $\sum_{\ell\ge2}(2\ell-1)^{-s}\le\lambda(3)-1<0.052$,
the equation fails as soon as $|e_1|>0.13$. Table~\ref{tab:e1} in Appendix~\ref{app:numerics}
shows that for each of these $p$ and each $b\ge3$ some $j\in I$ has $|e_1|>1.33$.

\emph{The case $\varepsilon=1$ and $p=3$.} Here $I=\{1,3\}$, $v_3=-2$, and the only $b\ge3$ is $b=5$,
with $\pi_5(1)=3$, $\pi_5(3)=1$ and $\eta_5=1$. The equation $r_1=r_3$ reads
$q_1-q_2-q_3=0$, that is, $P_{2n}(\frac{\pi}{12})-P_{2n}(\frac{\pi}{4})-P_{2n}(\frac{5\pi}{12})=0$. By
Lemma~\ref{lem:P-fourier} the left-hand side is $\sum_\ell(-1)^{\ell-1}f(2\ell-1)(2\ell-1)^{-s}$ with
$f(u)=\cos\frac{u\pi}{12}-\cos\frac{u\pi}{4}-\cos\frac{5u\pi}{12}$. Since $f(u+12)=-f(u)$, a check of
$u=1,3,\dots,11$ shows that $f(u)=0$ when $3\nmid u$ (for $u=1$ this is
$\cos15^\circ=\cos45^\circ+\cos75^\circ$), while $(-1)^{\ell-1}f(u)=-\frac{3\sqrt2}{2}\chi_{-8}(u/3)$ when
$u=2\ell-1=3w$. Hence the left-hand side equals $-\frac{3\sqrt2}{2}\,3^{-s}L(s,\chi_{-8})$, which is
nonzero because $L(s,\chi_{-8})\ge1+3^{-s}-5^{-s}-7^{-s}>0$ by the grouping used above.

This covers all cases, so the stabilizer is trivial.
\end{proof}

\begin{remark}\label{rem:deg-proof}
Two features of the proof are worth noting. First, comparing the weights at a single index
$j=1$, where all differences $q_j-q_d$ are of order $p^{-2}$, only shows that the stabilizer has
$O(\sqrt p)$ elements, because the correction $q_{k_0}/v_p$ is of order $p^{-1}$; the point is to choose
$j$ so that $b\theta_j$ is of constant size. Second, $e_1$ is the defect of the same equation for
$\cos t$ in place of $P_{2n}(t)$, to which $P_{2n}$ converges as $n\to\infty$. For $p=3$ this limit
equation holds exactly, which is why the case $p=3$ needs the second term.
\end{remark}

\begin{proposition}[Numerical confirmation]\label{prop:deg-numerics}
Counting the distinct conjugates
\[
  \sigma_a(A_{n,p})=\frac1p\sum_kq_k\sec\frac{a(2k-1)\pi}{4p},
\]
with exact rational $q_k$ and $90$-digit arithmetic for the cosines, gives $\deg A_{n,p}=2(p-1)$ for
$1\le n\le4$ and every prime $3\le p\le41$, in agreement with Theorem~\ref{thm:deg-full}.
\end{proposition}

\begin{remark}
Double-precision arithmetic is not sufficient for this computation: for $n\ge2$ and moderate
$p$ the conjugates are close together after scaling, and rounding produces apparent
coincidences that disappear at higher precision.
\end{remark}

\subsection{Heights of $A_{n,p}$}

\begin{proposition}\label{prop:height-upper}
For fixed $n\ge1$ and all odd primes $p$,
\[
  h(A_{n,p})\le(2n+1)\log p+\log\bigl(2+\log(2p)\bigr)+\kappa_n ,
\]
where $\kappa_n$ depends only on $n$. In particular $h(A_{n,p})=O_n(\log p)$.
\end{proposition}

\begin{proof}
For $k\ne k_0$, $\sec\theta_k=2\eta/(1+\eta^2)$ with $\eta=\omega_{8p}^{2k-1}$, and
$1+\eta^2=(1-\eta^4)/(1-\eta^2)$ is a unit because $\eta^2$ and $\eta^4$ have orders $4p$ and $2p$,
which are not prime powers \cite[Prop.~2.8]{Washington}. Hence every $p\,c_k$ is an algebraic
integer ($p\,c_{k_0}=\sqrt2$). By Proposition~\ref{prop:Anm-field} the $q_k$ have a common
denominator $D_n(4p)^{2n}$ with $D_n$ depending only on $n$, so $\delta A_{n,p}$ is an algebraic integer
for $\delta=D_n(4p)^{2n}p$. Then the leading coefficient of the minimal polynomial of $A_{n,p}$ over
$\Z$ divides $\delta^{\deg A_{n,p}}$, and by \cite[\S1.6]{BombieriGubler}
\[
  h(A_{n,p})\le\log\delta+\max_{\sigma}\log^+|\sigma(A_{n,p})| .
\]
Each $\sigma$ permutes the weights up to sign, so
$|\sigma(A_{n,p})|\le Q_0\sum_k c_k=\frac{Q_0}{p}\sum_k\sec\theta_k$ with
$Q_0=\max_kq_k\le P_{2n}(0)/\pi^{2n+1}=\beta(2n+1)/\pi^{2n+1}<1$. Since
$\sin x\ge\frac{2x}{\pi}$, we have $\sec\theta_k\le\frac{2p}{2p-2k+1}$, so
$\frac1p\sum_k\sec\theta_k\le2\sum_{i=1}^{p}\frac{1}{2i-1}\le2+\log(2p)$.
\end{proof}

The bound is much smaller than the trivial bound $O(p\log p)$ obtained by adding the heights of
the $p$ terms. A matching lower bound is not known to us.

\subsection{What the approximants can and cannot tell}\label{subsec:cannot-tell}
The sequence $A_{n,p}$ consists of algebraic numbers of growing degree converging to
$L_n=\lambda(2n+1)/\pi^{2n+1}$. Such information alone says nothing about the arithmetic nature
of $L_n$.

\begin{proposition}\label{prop:no-info}
For every real number $L$ there are algebraic numbers $\alpha_m$ with $\alpha_m\to L$,
$\deg\alpha_m\to\infty$ and $h(\alpha_m)\to\infty$. In particular this holds for algebraic $L$.
\end{proposition}

\begin{proof}
Choose rationals $q_m$ with $|q_m-L|<\frac1m$, let $M_m$ be an integer with
$\log M_m\ge m+2h(q_m)$, and put $\alpha_m=q_m+2^{1/m}/M_m$, which has degree $m$ over $\Q$.
Then $\alpha_m\to L$. Since $h(x)\le h(x+y)+h(y)+\log2$ and
$\log M_m=h(M_m)\le h(2^{1/m}/M_m)+h(2^{1/m})$ with $h(2^{1/m})=\frac{\log2}{m}$,
\[
  h(\alpha_m)\ge h\bigl(2^{1/m}/M_m\bigr)-h(q_m)-\log2
  \ge\log M_m-h(q_m)-2\log2\ge m-2\log2\to\infty .\qedhere
\]
\end{proof}

To deduce irrationality or transcendence of a limit from approximants, one needs
quantitative information: an approximation error that is small compared with a power of
the height, together with control of the degree, as in Liouville-type and
Nesterenko-type criteria \cite{Nesterenko}. For the DCT approximants the error is of order
$p^{-2n}$ by Theorem~\ref{thm:dct-limit}, while the degree is $2(p-1)$ and the height is
expected to be at least of order $\log p$; the error is far too large for such criteria to
apply. The approximants are therefore best regarded as explicit cyclotomic models of
$L_n$, whose structure (field of definition, degrees, linear relations) is of independent
interest, rather than as a route to irrationality.

\begin{remark}[What the conjectures give for $L_n$]\label{rem:Ln-conj}
Under the period conjecture of Kontsevich and Zagier \cite{KZ,Andre}, $\pi$ and $\zeta(2n+1)$ are
algebraically independent, so $L_n$ is transcendental. The algebraic independence of the odd
zeta values alone is not enough: it is compatible with $\zeta(2n+1)\in\Q\,\pi^{2n+1}$, that is, with
$L_n\in\Q$. What decides $L_n$ is the independence of $\pi$ from the odd zeta values; see
\cite[Proposition~7.4]{WeiII}. The weaker question whether $L_n$ is irrational is the question
whether $\zeta(2n+1)$ and $\beta(2n+1)$ are linearly independent over $\Q$. If the claimed proof
\cite{OAIzeta} of the algebraic independence of $\pi,\zeta(3),\zeta(5),\dots$ is accepted, every
$L_n$ is transcendental. This would not follow from the approximants $A_{n,p}$, for the reason
explained above.
\end{remark}

\section{Concluding remarks and open problems}\label{sec:concl}

The DCT-IV construction gives, for each odd zeta value, explicit cyclotomic approximants
with a sharp error bound, evaluates the block-sign periodic Dirichlet series, and leads to
the integral representation of Theorem~\ref{thm:intrep}, whose structure is the subject of
Part~II \cite{WeiII}. We list the questions that this work leaves open.

\begin{enumerate}[leftmargin=*]
  \item \textbf{Degrees of block-sign values.} Prove that $\mathcal S_n(M)/\pi^{2n+1}$ generates
        the field $F_M$ of Theorem~\ref{thm:block} for every $M$ (Proposition~\ref{prop:block-degree}).
        Theorem~\ref{thm:deg-full} settles $M=2p$; for composite $M$ the weights are no longer
        conjugate to one another, and the linear relations among them are more complicated.
  \item \textbf{Heights.} Find a lower bound for $h(A_{n,p})$ matching the upper bound
        $(2n+1)\log p+O_n(\log\log p)$ of Proposition~\ref{prop:height-upper}.
  \item \textbf{Other kernels.} The constructions of Sections~\ref{sec:dct} and~\ref{sec:intrep} rely
        on the DCT-IV and the secant kernel. Other discrete transforms (DCT-II, DST) and
        kernels ($\csc$, $\sec^2$) lead to analogous representations of $\beta(2n)$ and of
        $L$-values of other characters, which we have not explored systematically.
\end{enumerate}

\appendix
\section{Numerical data}\label{app:numerics}

The identities of Theorem~\ref{thm:intrep} for $n\le3$ hold numerically to within
$10^{-13}$. Proposition~\ref{prop:deg-numerics} was obtained with exact
rational coefficients and $90$-digit evaluation of the conjugates; Table~\ref{tab:vp} was
also checked in double precision, where the computed $v_p$ were within $10^{-9}$ of integers. The entries
of Table~\ref{tab:block} were checked against Balanzario's formula, the cotangent formula of
Remark~\ref{rem:balanzario} and direct summation, and Proposition~\ref{prop:block-degree} was obtained with exact
rational coefficients and $70$-digit arithmetic. Table~\ref{tab:e1} gives the data for the finite
computation in the proof of Theorem~\ref{thm:deg-full}.

\begin{table}[ht]
\centering
\caption{The case $5\le p\le31$ of Theorem~\ref{thm:deg-full}: for each odd $b$ with $3\le b<2p$,
$p\nmid b$, let $E(b)=\max_{j\in I}|e_1|$, and let $b^\ast$ be the $b$ minimizing $E(b)$. The proof
needs $E(b)>0.13$.}\label{tab:e1}
\small
\begin{tabular}{c|ccccccccc}
\toprule
$p$ & 5 & 7 & 11 & 13 & 17 & 19 & 23 & 29 & 31\\
$v_p$ & 6 & $-8$ & $-10$ & 14 & 16 & $-18$ & $-24$ & 30 & $-32$\\
$b^\ast$ & 9 & 3 & 21 & 25 & 33 & 37 & 45 & 57 & 61\\
$\min_bE(b)$ & 1.345 & 1.354 & 1.331 & 1.404 & 1.408 & 1.416 & 1.460 & 1.412 & 1.451\\
\bottomrule
\end{tabular}
\end{table}

The numbers $e_1$ are finite sums of cosines of rational multiples of $\pi$, evaluated in double
precision; the margin over the required bound $0.13$ is a factor of more than $10$.

\section*{Acknowledgments}
The second author expresses deep gratitude to Professor Thomas Dooling for his invaluable
discussions, insightful suggestions, and unwavering support during the early stages of this
work. The weekly discussions over several years before 2023 were instrumental in shaping this
research.

Parts of the exposition, several proofs in Section~\ref{sec:Anm}, and the
numerical checks were prepared with the assistance of AI tools (Anthropic's Claude, ChatGPT,
DeepSeek). All statements, proofs and
computations were checked by the authors, who take full responsibility for the content.

\end{document}